\documentclass[11pt,reqno]{amsart}
\usepackage[T1]{fontenc}
\usepackage{lmodern,amsmath,amssymb,mathtools,booktabs}
\usepackage[a4paper,margin=27mm]{geometry}
\usepackage[hidelinks]{hyperref}
\usepackage{graphicx}
\usepackage{ifpdf,epstopdf}
\usepackage{float}
\usepackage{caption}
\usepackage{xcolor}

\allowdisplaybreaks

\numberwithin{equation}{section}

\newtheorem{theorem}{Theorem}[section]
\newtheorem{lemma}[theorem]{Lemma}
\newtheorem{proposition}[theorem]{Proposition}
\newtheorem{corollary}[theorem]{Corollary}
\theoremstyle{definition}
\newtheorem{conjecture}[theorem]{Conjecture}

\DeclareMathOperator{\RePart}{Re}
\DeclareMathOperator{\ImPart}{Im}
\DeclareMathOperator{\lc}{lc}
\newcommand{\R}{\mathbb R}

\title[Schur stability of Gegenbauer Tur\'an expressions]{Schur Stability of Gegenbauer Tur\'an Expressions}
\author{Ming-Jian Ding}
\address{School of Mathematics and Statistics, Chongqing University of Posts and Telecommunications, Chongqing 400065, China}
\email{ding-mj@hotmail.com}
\author{Tony Newton}
\address{Newton Astro Labs, United Kingdom}
\email{tony.newton79@gmail.com}
\author{Jiang Zeng}
\address{College of Mathematics and Physics, Wenzhou University, Wenzhou 325035, China}
\address{Universit\'e Claude Bernard Lyon 1, CNRS UMR 5208, Institut Camille Jordan, France}
\email{zeng@math.univ-lyon1.fr}

\begin{document}
\begin{abstract}
We determine exactly when the balanced Tur\'an differences of the standard
Gegenbauer polynomials are weakly Schur stable in every degree. For
$0\le l<i\le j<k$ with $i+j=l+k$, all differences
$C_i^{(\lambda)}C_j^{(\lambda)}-C_l^{(\lambda)}C_k^{(\lambda)}$
have their zeros in the closed unit disk if and only if
$\lambda\in(0,1/2]\cup\{1\}\cup[3/2,\infty)$.
The proof gives a sharp comparison between
$|C_{k-1}^{(\lambda)}(z)C_{k+1}^{(\lambda)}(z)|$ and
$|C_k^{(\lambda)}(z)|^2$ for $|z|\ge1$.
For $\lambda\ge3/2$ the first quantity is at most the second, with equality only at
$k=1$, $\lambda=3/2$, and $z=\pm i$. For $0<\lambda\le1/2$ the
inequality is reversed and is strict for $|z|>1$. These comparisons
also yield stability for differences of products indexed by partitions
in dominance order. The proofs combine analytic estimates with exact
polynomial-positivity certificates.
At $\lambda=2$ a Chebyshev identity gives an independent,
computation-free proof. Through the Cayley transform, this settles
Ding and Zeng's conjecture on the Hurwitz stability of the type-$A$
minuscule Tur\'an expressions. We also show that all their nonzero
zeros are simple and nonreal.
\end{abstract}
\maketitle

\section{Introduction and main results}
For a polynomial sequence $(P_n)_{n\ge0}$ with $\deg P_n=n$, its
$n$th \emph{Tur\'an expression} is
\[
 P_n(z)^2-P_{n-1}(z)P_{n+1}(z).
\]
The classical inequality of Tur\'an \cite{T50} concerns the sign of
this expression for Legendre polynomials on $[-1,1]$. Szeg\H{o}
\cite{Sz48} gave further proofs and extensions. Bustoz and Ismail
\cite{BI97} used three-term recurrences to express Tur\'an determinants
as weighted sums of squares and establish positivity for several
symmetric orthogonal systems.

Chasse, Grabarek and Visontai \cite{CGV} studied a complex version of the
problem: where can a Tur\'an expression vanish? They obtained zero-free
regions for several polynomial families, including results for
Chebyshev and Hermite polynomials. Here we determine the positive
parameters for which the balanced Tur\'an differences of the standard
Gegenbauer polynomials have all their zeros in the closed unit disk,
uniformly over the indices. The proof compares the moduli of the two
products throughout the exterior of the disk.

We call a nonzero polynomial \emph{Schur stable} if all its zeros lie in
the open unit disk and \emph{Hurwitz stable} if all its zeros lie in the
open left half-plane. In the weak versions, zeros on the boundary are
allowed. See Borcea and Br\"and\'en \cite{BB09} for the general
framework of stable polynomials and \cite{Sch17,Rou77,Hur95,DY90}
for classical stability criteria. The Cayley transform
$$
 z=\frac{1+x}{1-x},\qquad x=\frac{z-1}{z+1}
$$
maps the open left half-plane onto the open unit disk and the
imaginary axis onto the unit circle, with the usual interpretation at
infinity. For $P$ of degree $d$, the transformed polynomial
$\mathcal C(P)(x)=(1-x)^dP((1+x)/(1-x))$ transfers the zero-location
problem between the two regions. The point $z=-1$ corresponds to
infinity.

Let $C_k^{(\lambda)}(z)$ be the Gegenbauer polynomials in their standard normalization, defined by
\begin{equation}\label{eq:gen}
 (1-2zt+t^2)^{-\lambda}=\sum_{k\ge0}C_k^{(\lambda)}(z)t^k,  \qquad \lambda>0,
\end{equation}
which satisfy the three-term recurrence
\begin{equation}\label{Gegen+poly+rec}
kC_k^{(\lambda)}(z)=2(k+\lambda-1)zC_{k-1}^{(\lambda)}(z)-(k+2\lambda-2)C_{k-2}^{(\lambda)}(z).
\end{equation}
The first few Gegenbauer polynomials are 
\begin{align*}
C_0^{(\lambda)}(z)=&1; \\
C_1^{(\lambda)}(z)=&2\lambda z; \\
C_2^{(\lambda)}(z)=&-\lambda+2\lambda(1+\lambda)z^2; \\
C_3^{(\lambda)}(z)=&-2\lambda(1+\lambda)z+\frac{4}{3}\lambda(1+\lambda)(2+\lambda)z^3.
\end{align*}
%Put $C_{-1}^{(\lambda)}=0$ and suppress the parameter when it is understood.
In particular, $C_k^{(\lambda)}(1)=(2\lambda)_k/k!$, where $(a)_j$ denotes the rising factorial. 

Gegenbauer polynomials are an important family of classical orthogonal polynomials, 
and are closely related to Jacobi polynomials.
For $\lambda=1/2$ and $\lambda=1$, they coincide with the Legendre polynomials 
and the Chebyshev polynomials of the second kind, respectively.
Thus, the Gegenbauer family provides a natural framework for studying properties shared by these classical orthogonal polynomials.
For $\lambda>0$, the Gegenbauer polynomials are orthogonal on $[-1,1]$ with respect to the weight function
$$
w_\lambda(z)=(1-z^2)^{\lambda-1/2}.
$$
All the zeros of $C_k(z)$ are simple and lie in $(-1,1)$; see \cite{DLMF,Szego}.  

The normalization in \eqref{eq:gen} matters here. In their study of
planar orthogonality on an ellipse, Akemann, Nagao, Parra and Vernizzi
\cite[Eq.~(5.30)]{ANPV21} use a Tur\'an determinant for Gegenbauer
polynomials normalized to take the value $1$ at $z=1$. They evaluate
it at a real argument $x>1$ determined by the semiaxes of the ellipse.
Dividing each polynomial by its value at $1$ generally rescales the
two products in a balanced difference by different factors. In the
standard normalization, we compare the moduli of the two products
throughout $|z|\ge1$ and use this comparison to locate the zeros of
their difference. The normalization at $1$ also arises in the
relation to generalized Narayana polynomials and the results of
Gao and Liu \cite{GL} discussed below.

The Cayley transform also connects the problem to the Hurwitz stability of 
the type-$A$ minuscule Tur\'an expressions, conjectured by Ding and Zeng \cite[Conjecture~15]{DZ}. 
These expressions correspond to Gegenbauer differences at $\lambda=2$. 
Related Hurwitz stability results for combinatorial families include those in
\cite{DZ+aam,Fis08,Zhu+jcta}.

\begin{theorem}\label{thm:main}
For every real $\lambda\ge3/2$, every integer $k\ge1$ and every complex number $z$ with $|z|\ge1$,
\begin{equation}\label{eq:goal}
 |C_{k-1}^{(\lambda)}(z)C_{k+1}^{(\lambda)}(z)|  \le |C_k^{(\lambda)}(z)|^2.
\end{equation}
Equality holds if and only if $k=1$, $\lambda=3/2$, and $z=\pm i$.
\end{theorem}

For balanced indices $0\le l<i\le j<k$, $i+j=l+k$, define
\begin{equation}\label{eq:strong}
   \Delta_{i,j;l,k}^{(\lambda)}(z)
 = C_i^{(\lambda)}(z)C_j^{(\lambda)}(z) - C_l^{(\lambda)}(z)C_k^{(\lambda)}(z).
\end{equation}

\begin{corollary}\label{cor:strong}
For $\lambda\ge3/2$, every polynomial in \eqref{eq:strong} has degree $i+j$ and is strictly Schur stable, 
except when $\lambda=3/2$ and $(l,i,j,k)=(0,1,1,2)$, in which case its two zeros are $\pm i$.
\end{corollary}

Let $\alpha = (\alpha_1 \geq \alpha_2 \geq \cdots)$ and $\beta=(\beta_1 \geq \beta_2 \geq \cdots)$ 
be partitions of the same integer, padded with zeros as needed. 
We say that $\alpha$ dominates $\beta$, written $\alpha\trianglerighteq\beta$, if 
$$
\sum_{i=1}^j\alpha_i \geq \sum_{i=1}^j \beta_i
$$
for every $j$.
For example, $(3,1)\trianglerighteq (2,2)$ because $3 > 2$ and $3+1=2+2$. 
In the balanced two-factor case, the same comparison is $(k,l) \trianglerighteq (j,i)$ because $k > j$ and $k+l=j+i$.
Let $\alpha,\beta$ be distinct partitions of the same integer, with $\alpha$ dominating $\beta$. 
Pad them with zeros to the same length and consider the difference
\begin{equation}\label{eq:major}
 \prod_{r}C_{\beta_r}^{(\lambda)}(z)-
 \prod_{r}C_{\alpha_r}^{(\lambda)}(z).
\end{equation}
\begin{corollary}\label{cor:dominance}
For $\lambda\ge3/2$ and distinct partitions $\alpha\trianglerighteq\beta$ of the same integer, the polynomial \eqref{eq:major} has degree $|\alpha|$ and is weakly Schur stable. It is strictly Schur stable except when $\lambda=3/2$ and $\beta$ is obtained from $\alpha$ by replacing one or more parts equal to $2$ by pairs of parts equal to $1$. In this exceptional case, its only boundary zeros are $\pm i$, both simple.
\end{corollary}

The parameter range in Theorem~\ref{thm:main} is natural. 
The smallest balanced expression is
\begin{equation}\label{eq:minimal}
 (C_1^{(\lambda)})^2(z)-C_0^{(\lambda)}(z)C_2^{(\lambda)}(z)=\lambda\bigl(1+2(\lambda-1)z^2\bigr).
\end{equation}
It follows that the expression in \eqref{eq:minimal} is weakly Schur stable if and only if
$$
 \lambda\in(0,1/2]\cup\{1\}\cup[3/2,\infty).
$$
At $\lambda=1$ the polynomial $C_k^{(1)}(z)$ reduces to the Chebyshev polynomial of the second kind $U_k(z)$. 
Recall the classical result $U_k(\cos\theta)=\sin((k+1)\theta)/\sin\theta$,
which implies that
\begin{align*}
 &\sin^2\theta[U_i(\cos\theta)U_j(\cos\theta)-U_l(\cos\theta)U_k(\cos\theta)] \\
 =  &\sin((i+1)\theta)\sin((j+1)\theta)-\sin((l+1)\theta)\sin((k+1)\theta).
\end{align*}
Using the identity $2\sin A\sin B=\cos(A-B)-\cos(A+B)$ and $i+j=l+k$, we obtain
\begin{align*}
 2\sin^2\theta[U_i(\cos\theta)U_j(\cos\theta)-U_l(\cos\theta)U_k(\cos\theta)] = \cos((i-j)\theta)-\cos((l-k)\theta).
\end{align*}
Using the further identity
$$
\cos A-\cos B=-2\sin\frac{A+B}{2}\sin\frac{A-B}{2},
$$
gives
$$
U_i(\cos\theta)U_j(\cos\theta)-U_l(\cos\theta)U_k(\cos\theta) 
= \frac{\sin((i-l)\theta)}{\sin\theta}\frac{\sin((j-l)\theta)}{\sin\theta},
$$
which is equivalent to $U_i(z)U_j(z)-U_l(z)U_k(z)=U_{i-l-1}(z)U_{j-l-1}(z)$, 
so all balanced differences are strictly Schur stable at $\lambda=1$.
For the remaining range $\lambda\in(0,1/2]$, 
the reverse comparison in Theorem \ref{thm:main} is established as follows.
\begin{theorem}\label{thm:reverse}
For $0<\lambda\le1/2$, $k\ge1$ and $|z|\ge1$,
\begin{equation}\label{eq:reverse-goal}
 |C_k^{(\lambda)}(z)|^2
 \le |C_{k-1}^{(\lambda)}(z)C_{k+1}^{(\lambda)}(z)|.
\end{equation}
The inequality is strict for $|z|>1$.
\end{theorem}

\begin{corollary}\label{cor:parameter-classification}
All balanced differences \eqref{eq:strong}
are weakly Schur stable if and only if
$$
 \lambda\in(0,1/2]\cup\{1\}\cup[3/2,\infty).
$$
For $0<\lambda\le1/2$, every dominance-indexed difference
\eqref{eq:major} with $\alpha\ne\beta$ has degree $|\alpha|$ and is
weakly Schur stable.
\end{corollary}

The proof of Theorem~\ref{thm:reverse} is given in
Section~\ref{sec:reverse}. The product argument in Section~\ref{sec:major}
then proves the lower branch of Corollary~\ref{cor:parameter-classification}.
Corollary~\ref{cor:strong} and the Chebyshev identity give the other
two branches for balanced differences, and \eqref{eq:minimal} gives necessity.

The initial motivation came from the type-A minuscule polynomials
\cite{DZ}. For $n\ge1$ these are defined by
\begin{equation}\label{exp+N}
 N_n(x):=\sum_{k=1}^n\frac{k(n-k)}{4n+2}\binom{2n+2}{2k+1}x^k.
\end{equation}
Thus $N_1(x)=0$, $N_2(x)=2x$, and $N_3(x)=8x+8x^2$. 
For $n \geq 1$, put
\begin{equation}\label{Tur+min+poly}
D_{n+1}(x)=N_{n+1}^2(x)-N_{n+2}(x)N_n(x).
\end{equation}
Ding and Zeng proved coefficientwise nonnegativity of the adjacent Tur\'an expressions $D_{n+1}(x)$
and conjectured their weak Hurwitz stability \cite[Conjecture~15]{DZ}.
In particular, there is an identity between the type-A minuscule polynomials $N_n(x)$ 
and the Gegenbauer polynomials $C_k^{(\lambda)}(z)$ with $\lambda=2$,
\begin{equation}\label{eq:cayley}
 z=\frac{1+x}{1-x},\qquad
 N_n(x)=2x(1-x)^{n-2}C_{n-2}^{(2)}(z)\quad(n\ge2).
\end{equation}
Indeed, Ding and Zeng \cite{DZ} proved that the polynomial $N_n(x)$ satisfies the identity 
\begin{align}\label{N-formula}
   N_n(y^2)
 = &\frac{n+1}{8}\biggl((1+y)^{2n}+(1-y)^{2n}\biggr)
   -\frac{1}{16y}\biggl((1+y)^{2n+2}-(1-y)^{2n+2}\biggr).
\end{align}
Set $w=(1+y)/(1-y)$. Then $z=(w+w^{-1})/2$. 
It is well known that the Chebyshev polynomials $T_n(z)$ and $U_n(z)$ satisfy
$$
T_n(z)=\frac{w^n+w^{-n}}{2} \qquad \text{and} \qquad  
U_{n-1}(z)=\frac{w^n-w^{-n}}{w-w^{-1}},
$$
which follows from the defining identity on the unit circle and hence holds identically.
Combining these identities, equation \eqref{N-formula} becomes
$$
N_n(x)=\frac{1}{4}(1-x)^n[nT_n(z)-zU_{n-1}(z)],
$$
By $(z^2-1)U_n'(z)=(n+1)T_{n+1}(z)-zU_n(z)$, the bracket equals $(z^2-1)U_{n-1}'(z)$.
Note that the Gegenbauer polynomial $C_{n}^{(\lambda)}$ satisfies 
$\frac{d}{dz}C_{n}^{(\lambda)}=2\lambda C_{n-1}^{(\lambda+1)}$.
Hence, $U_{n-1}'=2C_{n-2}^{(2)}$, which gives \eqref{eq:cayley} using $z^2-1=4x/(1-x)^2$.

%Tony Newton first resolved the conjecture for adjacent indices using a Chebyshev reduction. 
%The key identification that generalizes this approach is the Cayley transform
For $l\ge2$, the strict Hurwitz stability in the following corollary follows from Corollary~\ref{cor:strong} at $\lambda=2$ via \eqref{eq:cayley}. Section~\ref{sec:lambda2} also gives an independent proof at this parameter and treats the case $l=1$.

\begin{corollary}\label{thm:minstrong}
For $1\le l<i\le j<k$, $i+j=l+k=s$, the polynomial
$$
 \frac{N_i(x)N_j(x)-N_l(x)N_k(x)}{x^2}
$$
is strictly Hurwitz stable, has degree $s-4$, and has positive coefficients. 
The difference in the numerator has a zero of exact order two at the origin.
\end{corollary}

The adjacent case also admits a description of the multiplicities and nonreality of its nonzero zeros, proved in Section~\ref{sec:minuscule}.

\begin{theorem}\label{main}
For every $n\ge1$, put $D_{n+1}(x)=N_{n+1}^2(x)-N_n(x)N_{n+2}(x)$.
Then $D_{n+1}(x)$ has degree $2n$, a double zero at $0$, 
and $2n-2$ other zeros, all simple, nonreal and in the open left half-plane.
\end{theorem}

\subsection*{Relation to generalized Narayana polynomials}

In a recent paper, Gao and Liu \cite{GL} considered the Hurwitz stability of the generalized Narayana polynomial $N_n^{(r)}(x)$, 
which satisfies the recurrence 
\begin{equation}\label{gen+Nara+rec}
  (n+2r)N^{(r)}_{n+1}(x)=(2n+2r-1)(1+x)N^{(r)}_n(x)-(n-1)(1-x)^2N^{(r)}_{n-1}(x),
\end{equation}
with $N_0^{(r)}(x)=1$ and $N_1^{(r)}(x)=x$.
To distinguish our result from \cite[Theorem~1.4]{GL}, let $\widetilde C_k^{(\lambda)}(z)=C_k^{(\lambda)}(z)/C_k^{(\lambda)}(1)$. 
Their generalized Narayana polynomials $N^{(r)}_n(x)$ have, for $n\ge1$ and $\lambda=r+1/2$, 
the representation
$$
 N^{(r)}_n(x)=x(1-x)^{n-1}\widetilde C_{n-1}^{(\lambda)}\!\left(\frac{1+x}{1-x}\right).
$$
This follows immediately by comparing the three-term recurrences \eqref{Gegen+poly+rec} and \eqref{gen+Nara+rec} and their respective initial values. 
Their modulus comparison is in the reverse direction for the
\emph{normalized} Gegenbauer polynomials ($r>1/2$), 
away from the endpoints of the unit circle. 
In contrast, the quotient for the standard normalization differs from that for $\widetilde C_k^{(\lambda)}(z)$ by
$$
 \frac{C_{k-1}^{(\lambda)}(1)C_{k+1}^{(\lambda)}(1)}{(C_k^{(\lambda)}(1))^2}
  =\frac{k(k+2\lambda)}{(k+1)(k+2\lambda-1)}<1
 \quad(\lambda>1/2).
$$
Thus a reverse modulus inequality for $\widetilde C_k^{(\lambda)}(z)$ alone does not imply \eqref{eq:goal}. 
Theorem~\ref{thm:main} controls this modulus gap for the standard normalization. 
In the lower range of Theorem~\ref{thm:reverse} the scalar is at least one, 
and that theorem gives the reverse comparison
directly for the standard polynomials.

The proof of Theorem~\ref{thm:main} is computer-assisted but finite and exact:
Sections~\ref{sec:ratio}--\ref{sec:cutoff} establish a uniform degree cutoff,
using symbolic rational inequalities and a rational interval base case.
Section~\ref{sec:finite} treats the remaining degrees by establishing polynomial
positivity over the full parameter intervals. For Theorem~\ref{thm:reverse},
Section~\ref{sec:reverse} combines analytic estimates with two exact
verifications whose programs are supplied with the manuscript.

\section{The Cayley transformation and dominance}\label{sec:major}

Throughout the proofs, we suppress the parameter when it is clear from the context.
The identity $|1+x|^2-|1-x|^2=4\RePart x$ shows that the Cayley
transformation maps the open right half-plane to $|z|>1$, 
and its boundary (excluding the point corresponding to infinity) to $|z|=1$.
For any polynomial $P(z)$ of degree $d$ whose zeros all lie strictly inside the unit disk, 
$(1-x)^dP((1+x)/(1-x))$ has no zeros in the closed right half-plane. 
At $x=1$ the value equals $2^d\lc(P)\ne0$, where $\lc(P)$ is the leading coefficient of $P(z)$.

For a fixed $z$ in the closed exterior, write $R_j=C_j(z)/C_{j-1}(z)$ and $Q_j=R_{j+1}/R_j$. 
All these quotients are well defined. 
From \eqref{eq:goal}, $|Q_j|\le1$. For balanced indices $i+j=l+k$,
$$
 \frac{C_l(z) C_k(z)}{C_i(z) C_j(z)}
   =\prod_{a=1}^{i-l}\frac{R_{j+a}}{R_{l+a}}
   =\prod_{a=1}^{i-l}\prod_{b=l+a}^{j+a-1}Q_b.
$$
At least one factor has modulus strictly less than one except in the minimal case of \eqref{eq:minimal}. 
Moreover, $C_k(z)$ has degree $k$ and leading coefficient $2^k(\lambda)_k/k!$,
hence at infinity
\[
 Q_k(\infty)=q_k:=\frac{k(k+\lambda)}{(k+1)(k+\lambda-1)}<1
 \quad(\lambda>1),
\]
so that the leading coefficient difference in \eqref{eq:strong}
is positive. This proves Corollary~\ref{cor:strong}
from Theorem~\ref{thm:main}.

More generally, for partitions $\alpha\trianglerighteq\beta$ let $d_j=\sum_{h=1}^j(\beta'_h-\alpha'_h)$, 
where primes denote conjugate partitions. 
Dominance gives $d_j\ge0$, with some $d_j>0$ if $\alpha\ne\beta$,
and the finite product telescopes:
$$
\frac{\prod_r C_{\alpha_r}(z)}{\prod_r C_{\beta_r}(z)}=\prod_{j\ge1}Q_j^{d_j}.
$$
This is the modulus criterion of \cite[Proposition~2.2 and Remark~2.3]{GL}.
The full-degree assertion follows by taking the limit at infinity. 
For $\lambda=3/2$ a boundary zero is possible only when $d_j=0$ for all $j\ge2$ and $z=\pm i$. 
In that case $Q_1(\pm i)=1$ by \eqref{eq:minimal},
so both points are indeed zeros. Otherwise the polynomial has no boundary zeros. 
Equivalently, the exceptional partitions are obtained from $\alpha$ by replacing a positive number of parts equal to $2$ by twice as many parts equal to $1$, leaving every other part unchanged. Indeed $d_1>0$ and $d_j=0$ for $j\ge2$ are equivalent to $\beta'_1-\alpha'_1=d_1$, $\beta'_2-\alpha'_2=-d_1$, and equality of all subsequent conjugate parts. In this case the two boundary zeros are simple: the quotient of products is $Q_1^{d_1}$, and $1-Q_1$ has simple zeros at $\pm i$ by \eqref{eq:minimal}. This proves the claimed boundary characterization for \eqref{eq:major}.

In the lower range $0<\lambda\le1/2$, Theorem~\ref{thm:reverse} gives
$|Q_j(z)|>1$ for $|z|>1$. The same product formulas give nonvanishing
there for both \eqref{eq:strong} and \eqref{eq:major}. Since $q_j>1$
for $0<\lambda\le1/2$, their limits at infinity also show that the
leading coefficients of the two products are unequal. This proves the
lower-branch assertions of Corollary~\ref{cor:parameter-classification}.

\section{Consecutive ratios and an exterior sector}\label{sec:ratio}
The quotient $Q_k=C_{k-1}(y)C_{k+1}(y)/C_k^2(y)$ is analytic on the exterior
of the unit disk, including infinity, with $Q_k(\infty)=q_k<1$.
It is enough to prove $|Q_k|\le1$ on the unit circle. 
By the maximum modulus principle (see \cite[Chapter 12]{Rud87}), 
the maximum of the modulus of a holomorphic function on a bounded domain is attained on its boundary, 
provided that the function is continuous on the closure of the domain.
Therefore, the maximum modulus principle gives a strict inequality for $|y|>1$.

Let $p_j(y)=C_j(y)/\lc(C_j)$ be the monic polynomials and set
\begin{equation}\label{eq:monic}
 c_j=\frac{j(j+2\lambda-1)}{4(j+\lambda)(j+\lambda-1)},\quad
 z=y^{-2},\quad f_j(z)=\frac{p_j(y)}{yp_{j-1}(y)},\quad
 g_j=1-\frac{f_{j+1}}{f_j},\quad h_j=\frac{\lambda-1}{j(j+\lambda)}.
\end{equation}
The three-term recurrence gives $f_1=1$, $g_1=c_1z$ and
\begin{equation}\label{eq:rec}
 f_{j+1}=1-\frac{c_jz}{f_j},\qquad
 g_j=\frac{z}{f_j^2}(c_j-c_{j-1}+c_{j-1}g_{j-1})\quad(j\ge2).
\end{equation}
The sequence $c_j$ is increasing in $j \geq 2$ for $\lambda>1$
because
$$
c_j-c_{j-1}=\frac{\lambda(\lambda-1)}{2(j+\lambda-2)(j+\lambda-1)(j+\lambda)} > 0.
$$
By induction on $j$ and $c_{j} \geq c_{j-1}$,  \eqref{eq:monic} and \eqref{eq:rec} show that
the Taylor coefficients of $1/f_j$ and $g_j$ are nonnegative.
%The functions have no poles on a neighborhood of the closed disk, since the zeros of $p_j$ are in $(-1,1)$. 
The functions are analytic on a neighborhood of the closed unit disk, since the zeros of the monic Gegenbauer polynomials lie in $(-1,1)$. For $|z|\le1$, endpoint evaluation gives
\begin{equation}\label{eq:G}
 f_j(1)=\frac{j+2\lambda-1}{2(j+\lambda-1)},\qquad
 |g_j(z)|\le G_j:=g_j(1)=\frac{\lambda}{(j+\lambda)(j+2\lambda-1)}.
\end{equation}
Also, $Q_j=(1-g_j)/(1+h_j)$. In particular, $G_j\le h_j$ if and only if
\begin{equation}\label{eq:large}
 j\le(\lambda-1)(2\lambda-1).
\end{equation}
This gives the desired strict inequality except possibly at equality in \eqref{eq:large}. 
Equality in the triangle inequality for the Taylor series requires all its nonzero terms to have the same argument.
For $j\ge2$, $g_j$ has positive coefficients at both $z$ and $z^2$; 
hence its modulus is strictly less than $G_j$ for $|z|\le1$, $z\ne1$. 
At $z=1$ we have $0<g_j(1)<1$, so $|Q_j|<1$.
The case $j=1$ gives the unique exception in Theorem~\ref{thm:main}.

\begin{lemma}\label{lem:stieltjes}
For $j\ge1$ there are real $0\le a_i<1$ and $\omega_i\ge0$,
$\sum_i\omega_i=1$, such that
$$
 \frac1{f_j(z)}=\sum_i\frac{\omega_i}{1-a_i z}.
$$
Consequently $\RePart f_j(z)\ge f_j(\RePart z)$ for $|z|\le1$,
and $f_j(s)$ is nonincreasing for real $s\in[-1,1]$.
\end{lemma}
\begin{proof}
By strict interlacing, the partial fraction expansion of the ratio of monic polynomials is
\[
 \frac{p_{j-1}(y)}{p_j(y)}=\sum_{r:p_j(r)=0}\frac{\eta_r}{y-r},
 \qquad \eta_r=\frac{p_{j-1}(r)}{p_j'(r)}>0,\qquad \sum_r\eta_r=1.
\]
The last identity follows by comparison at infinity. Parity gives $\eta_{-r}=\eta_r$. Multiplying by $y$ and pairing the residues at $r$ and $-r$ yields a term $2\eta_r/(1-r^2z)$ for each $r>0$, and the constant term $\eta_0$ if zero is a root. This proves the claimed representation, including positivity and normalization of the weights.
For $z=x+it$,
$$
 \RePart\frac{z}{1-az}=\frac{x}{1-ax}-\frac{at^2}{(1-ax)|1-az|^2}.
$$
For $0\leq a<1$ and $-1\le x\le1$, the denominators are positive, so the inequality $\RePart z/(1-az) \leq x/(1-ax)$ holds.
Applying the representation to $1/f_{j}$ in \eqref{eq:rec} gives $\RePart f_j(z)\ge f_j(\RePart z)$ for $|z|\le1$ when $j \geq 2$; 
the case $j=1$ is immediate. 
For real $s\in[-1,1]$, differentiating the representation in the recurrence gives $f_{j+1}'(s)=-c_j\sum_i\omega_i/(1-a_i s)^2<0$. The function $f_1=1$ is constant. 
\end{proof}

\begin{proposition}\label{prop:sector}
For $\lambda\ge3/2$, $k\ge46$ and $|y|\ge1$ with
$\RePart(y^{-2})\le49/50$, inequality \eqref{eq:goal} is strict.
\end{proposition}
\begin{proof}
To prove inequality \eqref{eq:goal}, it suffices to show 
$$
|Q_j|=\left|\frac{C_{j-1}(y)C_{j+1}(y)}{C_j^2(y)}\right|=\frac{|1-g_j(z)|}{1+h_j} \leq \frac{1+|g_j(z)|}{1+h_j} < 1.
$$
More specifically, it suffices to prove $|g_j(z)|<h_j$. 
We proceed by induction on $j$.
Since $c_j$ is increasing in $j$, the induction hypothesis $|g_{j-1}(z)|<h_{j-1}$ gives, by \eqref{eq:rec}
$$
|g_j(z)| \leq \left|\frac{z}{f_j^2(z)}\right|(c_j-c_{j-1}+c_{j-1}|g_{j-1}(z)|) < \frac{c_j-c_{j-1}+c_{j-1}h_{j-1}}{|f_j^2(z)|}.
$$
Thus, we need to prove that the modulus of the right-hand side is less than $h_j$.
Put
$$
 \mathcal R_j=\frac{c_j-c_{j-1}+c_{j-1}h_{j-1}}{h_j}
 =\frac{j(j^2+5j\lambda-2j+4\lambda^2-4\lambda)}
 {4(j+\lambda-2)(j+\lambda-1)^2}.
$$
It remains to show that $\mathcal R_j < |f_j^2(z)|$.

Let $x_0=49/50$. Since $c_j<1/4$, 
comparison of the recurrence \eqref{eq:rec} at $x_0$ with 
the constant-coefficient recurrence with coefficient $1/4$ gives $f_j(x_0)\ge(1+\sqrt{1-x_0})/2>57/100$. 
Thus for $\RePart z\le x_0$ we have both $|f_j(z)|>57/100$ and $|f_j(z)|\ge f_j(1)$ by Lemma \ref{lem:stieltjes}. 
For $j\ge36$, by the representations of $\mathcal R_j$ and $f_j(1)$ in \eqref{eq:G}, 
the following rational inequalities hold (the symbolic checks are described below):
\begin{equation}\label{eq:sectorcert}
 \mathcal R_j<f_j^2(1) \le |f_j^2(z)| \quad(\lambda\ge j/6) ,\qquad
 \mathcal R_j<(57/100)^2 < |f_j^2(z)| \quad(3/2\le\lambda\le j/6).
\end{equation}

For the first rational inequality, multiply the difference by $4(j+\lambda-2)(j+\lambda-1)^2$ and substitute $j=36+a$, $\lambda=j/6+t$. The resulting polynomial has positive coefficients. For the second, use the same positive multiplier and substitute $j=36+a$, $\lambda=3/2+(j/6-3/2)t$, where $a\ge0$ and $0\le t\le1$. All four Bernstein coefficients in $t$ are polynomials with positive coefficients in $a$. Both checks, as well as the interval computations below, are reproduced in \texttt{verify\_revised\_sector.py}.

Next, we prove $|g_{35}(z)|<h_{35}$ for all $\lambda \geq 3/2$.
When $\lambda\ge5$, the inequality $|g_{35}(z)|<h_{35}$ follows immediately from \eqref{eq:large}.
%For the first, the cleared numerator of the positive difference has
%positive coefficients after $j=36+a$, $\lambda=j/6+t$. For the second,
%substitute $\lambda=3/2+(j/6-3/2)t$, $0\le t\le1$, $j=36+a$:
%the cleared numerator has four Bernstein coefficients in $t$, each a
%polynomial with positive coefficients in $a$. The explicit symbolic tests
%are included in \texttt{verify\_aux.py}.
For $3/2 \leq \lambda \leq 5$,
we construct two real sequences $F_j$ and $B_j$ such that
\begin{equation}\label{seq+F+B}
f_j(x_0)\geq F_j,
\qquad
|g_j(z)|\leq B_j.
\end{equation}
For a parameter interval $\lambda\in[L,U]$, we initialize $F_1=1$ and $B_1=c_1(L)$,
define $F_2=1-x_0c_1(L)$, and then recursively define, for $j=2,\ldots,35$,
$$
F_{j+1}=1-\frac{x_0c_j(L)}{F_j}
$$
and
$$
B_j=
\frac{d_j+c_{j-1}(L)B_{j-1}}{F_j^2},
$$
where
$$
d_j= \frac{U(U-1)}{2(j+L-2)(j+L-1)(j+L)}.
$$
These estimates follow from the fact that $c_j(\lambda)$ is decreasing in
$\lambda$, together with the explicit formula for $c_j(\lambda)-c_{j-1}(\lambda)$.
The resulting sequences $(F_j)_j$ and $(B_j)_j$ satisfy \eqref{seq+F+B}.

We divide the parameter range $[3/2,5]$ into the following eleven intervals:
\begin{align*}
[1.5,1.6],\ [1.6,1.7],\ [1.7,&1.8],\ [1.8,1.9],\ [1.9,2.0], \\
[2.0,2.5],\ [2.5,3.0],\ [3.0,3.5],\ & [3.5,4.0],\ [4.0,4.5],\ [4.5,5.0].
\end{align*}
Applying the above recurrence on each interval gives the following upper bounds:
\begin{table}[ht]\centering
\caption{The upper bound of $B_{35}/h_{35}(L)$}
\begin{tabular}{cc}
\toprule
\text{parameter interval} & $B_{35}/h_{35}(L)$ \\% \text{(upper bound)} \\ 
\midrule
$[1.5,1.6]$ & 0.544020 \\
$[1.6,1.7]$ & 0.546012 \\
$[1.7,1.8]$ & 0.551245 \\
$[1.8,1.9]$ & 0.558175 \\
$[1.9,2.0]$ & 0.565965 \\
$[2.0,2.5]$ & 0.931926 \\
$[2.5,3.0]$ & 0.884545 \\
$[3.0,3.5]$ & 0.865570 \\
$[3.5,4.0]$ & 0.853336 \\
$[4.0,4.5]$ & 0.842209 \\
$[4.5,5.0]$ & 0.830631 \\
\bottomrule
\end{tabular}
\end{table}
The displayed decimals are rigorous upper bounds, obtained by rounding the exact rational ratios upward to six decimal places. Each interval satisfies $B_{35}<h_{35}(L)$.
Note that 
$$
h_{35}(\lambda)=\frac{\lambda-1}{35(35+\lambda)}
$$
is increasing in $\lambda$. 
Hence, for $\lambda\in[L,U]$,
$$
|g_{35}(z)| \leq B_{35} < h_{35}(L) \leq h_{35}(\lambda).
$$
This establishes the base case and completes the induction.
%This proves the required initial condition.
%on each of the $350$ rational intervals $[L,U]$ of width $1/100$ covering
%$[3/2,5]$, initialize $F=1$, $B=0$ and for $j=1,\ldots,35$ update
%simultaneously
%\[
% B\leftarrow\frac{d_j+c_{j-1}(L)B}{F^2},\qquad
% F\leftarrow1-\frac{x_0 c_j(L)}F ,
%\]
%where $c_0=0$, $d_1=c_1(L)$ and
%$d_j=U(U-1)/[2(j+L-2)(j+L-1)(j+L)]$ for $j\ge2$.
%Here $c_j$ decreases as $\lambda$ increases; $d_j$ bounds
%$c_j-c_{j-1}$ from above. Lemma~\ref{lem:stieltjes} and \eqref{eq:rec}
%show that $F$ bounds the needed $f_j$ from below and $B$ bounds $|g_j|$
%from above. The exact rational computation with outward rounding
%to multiples of $10^{-14}$ verifies $F>0$ and $B/h_{35}(L)<7/10$
%in all intervals. Since $h_j$ increases with $\lambda$, this proves the
%base case. Equations \eqref{eq:sectorcert} then propagate the bound
%for every $j\ge36$, and $|Q_j|<1$ follows.
\end{proof}

\section{Squared moduli and lower-half coefficient positivity}\label{sec:coeff}
On the unit circle, let $y=e^{i\theta}$, $u=\sin^2\theta$ and $b=\lambda+1/2$. 
We denote falling factorials by $k^{\underline j}$.
The normalized squared modulus is the polynomial
\begin{equation}\label{eq:product}
 \mathcal U_k(u)=\frac{|C_k(y)|^2}{C_k^2(1)}
 =\sum_{j=0}^{\lfloor k/2\rfloor} A_{k,j}u^j,
 \qquad A_{k,j}=\frac{k^{\underline{2j}}(k+2\lambda)_{2j}}
 {4^j j!(b)_j(b)_{2j}}.
\end{equation}

Indeed, the Gegenbauer product formula in \cite[Formula (7)]{Berg70} states that, for $\lambda>0$,
\begin{equation}\label{eq+pro+gen}
\frac{C_k(x)C_k(y)}{C_k^2(1)} 
=\frac{\Gamma(b)}{\sqrt{\pi}\Gamma(\lambda)}
\int_{-1}^{1}\frac{C_k\left(xy+\sqrt{1-x^2}\sqrt{1-y^2}\,s\right)}{C_k(1)}(1-s^2)^{\lambda-1}\,ds,
\end{equation}
where the measure is normalized by
$$
\frac{\Gamma(b)}{\sqrt{\pi}\Gamma(\lambda)}
\int_{-1}^{1}(1-s^2)^{\lambda-1}\,ds=1.
$$
Equivalently, let $S$ be a random variable on $[-1,1]$ with density
$$
f_\lambda(s)=\frac{\Gamma(b)}{\sqrt{\pi}\Gamma(\lambda)}(1-s^2)^{\lambda-1}.
$$
Then \eqref{eq+pro+gen} can be written as
$$
\frac{C_k(x)C_k(y)}{C_k^2(1)}
=\mathbb E\left[\frac{C_k\left(xy+\sqrt{1-x^2}\sqrt{1-y^2}\,S\right)}{C_k(1)}\right].
$$
Since $C_k(x)$ has real coefficients, $C_k(\overline{x})=\overline{C_k(x)}$.
The product formula extends to complex arguments by polynomial identity after integration (odd powers of $s$ vanish). Taking $x=e^{-i\theta}$ and $y=e^{i\theta}$, with conjugate square roots, gives 
$$
  \mathcal U_k(u)
 =\mathbb E\left[\frac{C_k(1+2\sqrt{u}S)}{C_k(1)}\right].
$$

The Taylor expansion of $C_k^{(\lambda)}(1+z)$ at $z=0$, together with
$$
\frac{d^j}{dx^j}C_k^{(\lambda)}(x)
=2^j(\lambda)_jC_{k-j}^{(\lambda+j)}(x),
\qquad
C_k^{(\lambda)}(1)=\frac{(2\lambda)_k}{k!},
$$
gives
$$
\frac{C_k^{(\lambda)}(1+z)}{C_k^{(\lambda)}(1)}
=\sum_{j=0}^k\frac{k^{\underline j}(k+2\lambda)_j}{2^j j!(b)_j}z^j.
$$
Consequently,
\begin{equation}\label{U+dec+ex}
\mathcal U_k(u)
=\sum_{j=0}^k\frac{k^{\underline j}(k+2\lambda)_j}{j!(b)_j}u^{j/2}\mathbb E[S^j].
\end{equation}
By symmetry of $S$, the odd moments vanish, while the even moments are
\begin{equation*}
\mathbb E[S^{2j}]
=\frac{\Gamma(b)}{\sqrt\pi\Gamma(\lambda)}\int_{-1}^{1}s^{2j}(1-s^2)^{\lambda-1}\,ds
=\frac{\Gamma(b)}{\sqrt\pi\Gamma(\lambda)}\int_0^1t^{j-\frac12}(1-t)^{\lambda-1}\,dt,
\end{equation*}
so that
\begin{equation}\label{S+ex}
\mathbb E[S^{2j}]
=\frac{\Gamma(b)}{\sqrt\pi\Gamma(\lambda)}B\left(j+\frac12,\lambda\right)
=\frac{\Gamma(b)}{\sqrt\pi\Gamma(\lambda)}\frac{\Gamma(j+1/2)\Gamma(\lambda)}{\Gamma(j+1/2+\lambda)}
=\frac{(1/2)_j}{(b)_j},
\end{equation}
where $B(a,b)$ is the beta function.
Combining \eqref{U+dec+ex} and \eqref{S+ex} gives \eqref{eq:product}.

%Alternatively the product formula follows by the spherical harmonic addition theorem 
%for half-integral parameters and rational continuation of each polynomial coefficient.

Put
\begin{equation}\label{eq:F}
 r=\frac{k(k+2\lambda)}{(k+1)(k+2\lambda-1)},\qquad
 F_k(u)=\mathcal U_k^2(u)-r^2\mathcal U_{k-1}(u)\mathcal U_{k+1}(u)=\sum_m F_{k,m}u^m .
\end{equation}
Inequality \eqref{eq:goal} on the circle is equivalent to $F_k(u)\ge0$.
Although all coefficients of $\mathcal U_k(u)$ are positive, 
the coefficients of $F_k(u)$ need not be nonnegative; 
in particular, the leading coefficient for odd $k$ is negative. 
We first consider the coefficients in the lower half of the degree range.

\begin{theorem}\label{thm:lower}
For $k\ge46$ and $\lambda\ge3/2$,
\[
 F_{k,m}>0\quad(2\le m\le\lfloor k/2\rfloor),\qquad
 F_{k,0}+F_{k,1}u+F_{k,2}u^2>\tfrac14 F_{k,0}\quad(u\in\R).
\]
\end{theorem}
\begin{proof}
Write $L=k+2\lambda-1$ and define weights, extended by zero outside
the support $0\le j\le\lfloor(k+1)/2\rfloor$,
\[
 w_j=\frac{A_{k+1,j}}{(L+2j)(L+1+2j)} .
\]
For $a=2j$ the coefficient ratios give
\begin{align*}
 A_{k+1,j}&=w_j(L+a)(L+1+a),\\
 A_{k,j}&=w_j\frac{L+1}{k+1}(k+1-a)(L+a),\\
 A_{k-1,j}&=w_j\frac{L(L+1)}{k(k+1)}(k+1-a)(k-a).
\end{align*}
These formulas include the parity boundary 
because the zero factors terminate the relevant polynomials. 

For $m\le\lfloor k/2\rfloor$, 
let $J$ have the symmetric distribution $\Pr(J=j)=w_jw_{m-j}/Z_m$, $Z_m=\sum_jw_jw_{m-j}>0$, and put $T=2J-m$.
Thus, the distribution of $T$ is symmetric about zero, so that $\mathbb E T^{2j+1}=0$ for each nonnegative integer $j$.
Let $N=k+\lambda$, $d=\lambda-1$, $t_m=m+d$, $A=k+1-m=N-t_m$ and $B=L+m=N+t_m$.
The relevant factors can therefore be rewritten as
 \begin{align*}
  L+a=B+T,\quad  k+1-a=A-T, \quad L+2m-a=B-T, \quad k+1+a-2m=A+T.
\end{align*}
For the convolution the square $U_k^2(u)$ gives $(A^2-T^2)(B^2-T^2)$, 
and the mixed product $U_{k-1}(u)U_{k+1}(u)$ gives $r$ times $(A-T)(A-1-T)(B+1-T)(B-T)$. 
Hence, 
$$
F_{k,m} = \frac{(L+1)^2}{(k+1)^2} \sum_{j=0}^mw_jw_{m-j}P_j(T),
$$
where $P_j(T)$ is defined by
$$
P_j(T):=(A^2-T^2)(B^2-T^2)-r(A-T)(A-1-T)(B+1-T)(B-T).
$$
Expanding and using symmetry yields the following fourth-moment identity:
\begin{equation}\label{eq:fourth}
 F_{k,m}=\frac{(L+1)^2}{(k+1)^2}Z_m
 \bigl(H_0+H_2\mathbb E T^2+H_4\mathbb E T^4\bigr),
\end{equation}
where
\begin{equation*}
\begin{split}
 H_0&=AB[AB-r(A-1)(B+1)],\\
 H_2&=-(A^2+B^2)-r(6N^2-2t_m^2-2t_m-1),\qquad H_4=1-r.
\end{split}
\end{equation*} 
In the stated range $H_2<0$ and $H_4>0$.

We bound the variance using a discrete Gaussian. 
From the definitions of $w_j$ and $A_{k,j}$, 
for $\delta=j-(m-1)/2\ge0$ the ratio $p_{j+1}/p_j$, where $p_j=\Pr(J=j)$, is
$$
 \prod_{\alpha\in\{0,b-1,b/2-1,(b-1)/2\}}
 \frac{m-j+\alpha}{j+1+\alpha}\,
 \frac{(A+1-2\delta)(A-2\delta)(B-1+2\delta)(B+2\delta)}
 {(A+1+2\delta)(A+2\delta)(B-1-2\delta)(B-2\delta)} .
$$
Using $\operatorname{arctanh}x\ge x$ and $\operatorname{arctanh}x-\operatorname{arctanh}y\ge x-y$ 
for $0\le y\le x<1$, 
and the arithmetic--harmonic mean inequality on the first four denominators, 
the ratio is at most $e^{-2S\delta}$, where
\begin{equation}\label{eq:S}
 S=\frac8{m+\lambda+1/4}
   +2\left(\frac1{A+1}+\frac1A-\frac1{B-1}-\frac1B\right)>0.
\end{equation}
Here $B-1\ge A+1$ for $m\ge2$. 
The likelihood ratio to the symmetric Gaussian mass proportional to $e^{-S(j-m/2)^2}$ 
on the full integer lattice is nonincreasing with distance from the center 
(and zero off the finite support). 
Single crossing gives the variance comparison.

For even $m$, Poisson summation on the integer lattice yields $\mathbb E T^2\le2/S$: 
differentiating the theta sum shows that its variance correction is negative. 
On the half-integer lattice, the absolute correction to the Gaussian variance of $J$ is at most
$$
 \frac{2\pi^2}{S^2}\,
 \frac{Q(1+Q)}{(1-Q)^3(1-2Q/(1-Q))},\qquad Q=e^{-\pi^2/S}.
$$
For odd $m\ge9$ and $k\ge2m$,
$S\le 8/(m+7/4)+2/(m+2)+2/(m+1)<8/7$.
Writing $v=\pi^2/S>39/5$, the function $v^2e^{-v}$ decreases there;
$e^{39/5}>2000$, $\pi^2>9$ show that the displayed correction is less than $1/128$. 
Therefore $\mathbb E T^2<2/S+1/32$.
For the even and the odd ranges it now suffices to check
\begin{equation}\label{eq:variancecert}
 H_0 S+H_2(2+\varepsilon S)>0
 \quad(k\ge2m,\ \lambda\ge3/2),
 \quad (m_0,\varepsilon)=(2,0),(9,1/32),\quad m\ge m_0 .
\end{equation}
The denominators are positive. 
Substitution of $m=m_0+a$, $k=2m+c$, $\lambda=3/2+t$ in the cleared numerators 
gives polynomials with $108$ and $199$ positive coefficients, respectively, including positive constant terms; see \texttt{verify\_aux.py}. 
This proves positivity of the coefficients in the lower half of the degree range except for $m=3,5,7$.

For these values, we use the exact finite convolution. 
Set $E_j=(k+1)^2 L^2 F_{k,j}$; explicitly,
$$
 E_j=\sum_{i=0}^j\bigl[
 (k+1)^2L^2 A_{k,i} A_{k,j-i}
 -k^2(L+1)^2 A_{k-1,i}A_{k+1,j-i}\bigr].
$$
After substituting $k=46+c$ and $\lambda=3/2+t$, the cleared numerators for $j=3,5,7$ 
have $152$, $348$ and $624$ positive coefficients, respectively. 
The same test for $j=2$ gives $E_2>0$. 
Finally $3E_0E_2-E_1^2$ has a cleared numerator with $122$ positive coefficients under the same substitution. 
All these tests use rational arithmetic and are reproduced in \texttt{verify\_aux.py}. 
Completing the square proves the quadratic bound, since $F_{k,0}=1-r^2>0$.
\end{proof}

\section{A uniform degree cutoff}\label{sec:cutoff}
\subsection{A sharper endpoint bound}
We now bound the contribution of the terms of degree $m \ge \lfloor k/2\rfloor+1$ in $F_k(u)$. 
Writing
$$
\mathcal U_k(u)^2=\sum_{m \geq 0} B_m u^m,\qquad
\mathcal U_{k-1}(u)\mathcal U_{k+1}(u)=\sum_{m \geq 0} D_m u^m,
$$
where $B_m,D_m \ge0$, we have $B_m-r^2D_m\ge-r^2D_m\ge-D_m$, since $r^2<1$. 
Thus, for $u \ge 0$,
\begin{equation}\label{dec+f_k}
F_k(u)\ge \sum_{m=0}^{M-1}F_{k,m}u^m -\sum_{m\ge M}D_mu^m,
\end{equation}
where $M=\lfloor k/2\rfloor+1$.
Consequently, by Theorem \ref{thm:lower} it suffices to bound the tail sum.

Put $v=u^{1/4}$, $x=2N^2\sqrt u$ and
$$
 a_j=\frac1{16^j j!(b)_j(b)_{2j}},\qquad
 P_{\sigma,j}=\prod_{r=0}^{2j-1}
 \left[(1+\sigma/N)^2-\frac{(\lambda+r)^2}{N^2}\right].
$$
The product formula \eqref{eq:product} gives 
$\mathcal U_{k+\sigma}=\sum_j a_j x^{2j}P_{\sigma,j}$ for $\sigma=0,\pm1$,
where the sums terminate at $j=\lfloor(k+\sigma)/2\rfloor$. Each nonzero coefficient
with $\sigma=\pm1$ has $0<P_{\sigma,j}\le(1+1/N)^{4j}$.

\begin{lemma}\label{lem:end}
For $k\ge46$, $\lambda\ge3/2$, the strict comparison holds on the circle whenever
\begin{equation}\label{eq:end}
 x\le k^2/15,\qquad\text{equivalently}\qquad
 v\le\frac{k}{\sqrt{30}(k+\lambda)}.
\end{equation}
\end{lemma}
\begin{proof}
Since $b\ge2$ and $(2j+1)!\ge4^j(j!)^2$, which follows $4^j=\sum_{i=0}^{2j}\binom{2j}{i}\le(2j+1)\binom{2j}{j}$,
$$ 
a_j\le\frac1{64^j(j!)^4}.$$
Using $\sum_{j=0}^m\binom mj^4\le16^m$, 
the coefficient of $x^{2m}$ in $\mathcal U_{k-1}\mathcal U_{k+1}$ is at most $(1+1/N)^{4m}/[4^m(m!)^4]$. 
%Put $M=\lfloor k/2\rfloor+1$. 
%It suffices to bound the tail
%$$
%\mathcal R=\sum_{m\ge M}T_m,\qquad T_m=\frac{(1+1/N)^{4m}x^{2m}}{4^m(m!)^4},
%$$
%since the omitted coefficients of $\mathcal U_k^2$ are nonnegative and $r^2<1$.

Define the tail bound 
$$
\mathcal R:=\sum_{m\ge M}T_m,\qquad\text{where} \quad T_m=\frac{(1+1/N)^{4m}x^{2m}}{4^m(m!)^4}.
$$
Assume $x\le k^2/15$. Stirling's lower bound gives
$$
T_M\le\frac{e^{4M/N}}{4\pi^2M^2}\left(\frac{4e^4}{225}\right)^M.
$$
Here $4M/N\le192/95$, $e^{4M/N}<8$, $4e^4/225<973/1000$, and $\pi^2>9$. 
Also $T_{m+1}\le T_m/50$ for $m\ge M$, $k \geq 46$ and $\lambda\geq 3/2$, since
$$
  \frac{T_{m+1}}{T_m}
 =\frac{(1+1/N)^4x^2}{4(m+1)^4} 
  \leq \frac{(1+1/N)^4k^4}{900(\lfloor k/2\rfloor+1)^4}
  \leq \frac{16}{900}\left(1+\frac{1}{N}\right)^4 
  \leq \frac{16}{900}\left(\frac{48}{47}\right)^4<\frac{1}{50}.
$$
Thus, using $M\ge24$,
\begin{align*}
\mathcal R =\sum_{m \geq M} T_m \leq \sum_{m\geq M} \left(\frac{1}{50}\right)^{m-M}T_M  &<\frac{50}{49}\frac{8}{36M^2}\left(\frac{973}{1000}\right)^M
<\frac{6}{49M^2}\le\frac1{2(k+1)(k+2)}.
\end{align*}
The last inequality follows from $k+1\le2M$, $k+2\le2M+1$, and $M/[4(2M+1)]\ge6/49$. 
Finally
$$ 
F_{k,0}=1-r^2\ge1-r=\frac{2\lambda-1}{(k+1)(k+2\lambda-1)}\ge\frac2{(k+1)(k+2)}.
$$
Thus the tail $\mathcal R$ is smaller than $F_{k,0}/4$. Combining Theorem~\ref{thm:lower} and \eqref{dec+f_k} proves $F_k(u)>0$ on the unit circle as desired.
\end{proof}

\subsection{A Stieltjes chord estimate}
\begin{lemma}\label{lem:chord}
For $|z|=1$ and $\delta=|1-z|/2\le1/10$,
\begin{equation}\label{eq:chord}
 \Re f_j(z)\ge2 f_j(1-7\delta/5)-f_j(1-14\delta/5).
\end{equation}
\end{lemma}
\begin{proof}
Write $Q_a(s)=s/(1-as)$ for $0\le a<1$. Since $\Re z=1-2\delta^2$, direct subtraction gives
\begin{align*}
&2Q_a(1-7\delta/5)-Q_a(1-14\delta/5)-\Re Q_a(z)\\
&=\frac{2\delta^2[(1-a)(25-24a)+105a(1+a)\delta-98a^2\delta^2]}
{(5-5a+7a\delta)(5-5a+14a\delta)((1-a)^2+4a\delta^2)}\ge0.
\end{align*}
All denominators are positive, and the numerator is nonnegative for the stated range. 
Averaging with the Stieltjes weights from Lemma~\ref{lem:stieltjes} and using the recurrence for $f_j$ yields the desired inequality. 
The case $j=1$ is immediate from $f_1=1$.
\end{proof}

\subsection{Improved far-phase contraction}
\begin{theorem}\label{thm:far}
Let $k\ge46$, $0<u\le1/100$. 
The strict comparison holds if either $kv\ge6\lambda$ with $\lambda\ge3/2$, or $kv\ge3\lambda$ with $\lambda\ge5$.
\end{theorem}
\begin{proof}
Set $A=6$ or $A=3$, respectively, and assume $kv\ge A\lambda$. 
Since $v=u^{1/4}$, we have $0<v<1/3$.
Furthermore, combining $z=y^{-2}=e^{-2i\theta}$, $u=\sin^2\theta$ and $\delta=|1-z|/2$ gives $\delta=v^2\le1/10$. 
For $j\ge\lceil3k/4\rceil \geq 35$, the definition of $c_j$ in \eqref{eq:monic} gives $c_j \leq 1/4$ when $\lambda \geq 3/2$.
Induction using the recurrence \eqref{eq:rec} shows that the first radial value in \eqref{eq:chord} satisfies
$$ 
f_j(1-7v^2/5)\ge\frac{1+\sqrt{7/5}\,v}{2},
$$
where the comparison starts at $f_1=1$, above the larger fixed point.  
For the second radial value start at $i_0=\lceil k/2\rceil$ with $f_{i_0}(1-14v^2/5)\le1$ 
since $0 \leq f_j(x) \leq 1$ for $0 \leq x \leq 1$ and $j \geq 1$ by Lemma \ref{lem:stieltjes}. 
For $i\ge i_0$,
$$
4c_i=1-\frac{\lambda(\lambda-1)}{(i+\lambda)(i+\lambda-1)}\ge1-\frac{4v^2}{A^2},
$$
by the assumption $kv\ge A\lambda$.

Next, we introduce a sequence $(s_n)_n$ defined by $s_{n+1}=1-D/s_n$, starting at $s_0=1$, 
with $D=(1-L_A^2v^2)/4$ and $L_A=\sqrt{14/5+4/A^2}$.
%Consequently its recurrence is bounded above by iteration of $s\mapsto1-D/s$, starting at one,  
The fixed points $s_\pm=(1\pm L_Av)/2$ are positive and satisfy
$$
s_{+}s_{-}=D \qquad \text{and} \qquad s_{+}+s_{-}=1.
$$ 
Using 
$$
\frac{s_{n+1}-s_{+}}{s_{n+1}-s_-}=\frac{s_{-}}{s_{+}}\frac{s_{n}-s_{+}}{s_n-s_-},
$$
the iterate after $n=j-i_0$ steps equals
$$ 
s_n=s_++L_Av\frac{\rho^{n+1}}{1-\rho^{n+1}},\qquad \rho=\frac{s_-}{s_+}\le e^{-2L_Av},
$$
where the inequality follows from
$$
\ln \rho = \ln\frac{1-L_Av}{1+L_Av} \leq -2L_Av,
$$
with $0 < L_Av < 1$.

For $i\ge i_0$, the preceding bound on $4c_i$ implies
$c_i(1-14v^2/5)\ge D$. Since $f_{i_0}(1-14v^2/5)\le s_0=1$, the monotonicity of the map $s\mapsto1-D/s$ on the positive real axis and the recurrence imply, inductively,
\[
 f_{i_0+n}(1-14v^2/5)\le s_n\qquad(n\ge0).
\]
Since 
$n+1\ge k/4$, $L_A>5/3$, and $kv\ge9$ in both cases, we have $\rho^{n+1}\le e^{-5kv/6}\le e^{-15/2}<1/1000$. 
Hence, by Lemma \ref{lem:chord} 
$$ 
   |f_j(z)|\ge \RePart f_j(z)
 > 2f_j(1-7\delta/5)-s_{j-i_0}
 > \frac{1}{2} + \left[\sqrt{7/5}-L_A\left(\frac{1}{2}+\frac{1}{999}\right)\right]v  
 > \frac{1}{2}+sv,
$$
where $s=8/25$ for $A=6$, and $s=7/25$ for $A=3$. 
For the latter comparisons one can use $\sqrt{7/5}>1183/1000$, $L_6<1707/1000$, and $L_3<1802/1000$.

Put $B_j=|g_j|/h_j$. Equation \eqref{eq:rec} and $c_{j-1}<1/4$ imply
\begin{equation}\label{eq:affine}
   B_j
 \le \frac{c_{j-1}h_{j-1}}{|f_j^2(z)|h_j}\frac{|g_{j-1}|}{h_{j-1}}+\frac{c_j-c_{j-1}}{|f_j^2(z)|h_j} 
 \le \frac{(1+qv)^2B_{j-1}+pv}{(1+2sv)^2},
\end{equation}
where the constants $p$ and $q$ are given in Table \ref{Table+para+spq}.
Indeed, $h_{j-1}/h_j\le(1+11/(8k))^2$ since $j-1\ge3k/4-1\ge8k/11$. 
The exact forcing term before division by $|f_j^2(z)|$ is
$$
\frac{c_j-c_{j-1}}{h_j}=\frac{\lambda j}{2(j+\lambda-1)(j+\lambda-2)}.
$$
After multiplying this by $4$, for $\lambda\ge3/2$ it is bounded by $2\lambda j/(j^2-1/4)\le27\lambda/(10k)$; 
for $\lambda\ge5$ it is at most $2\lambda/j\le8\lambda/(3k)$. 
Since $kv\ge A\lambda$, the constants in \eqref{eq:affine} may be chosen as follows:
\begin{table}[ht]
\centering
\caption{Constants used in the contraction estimate}
\label{Table+para+spq}
\begin{tabular}{@{}lcc@{}}
\toprule
parameter & $A=6,\ \lambda\ge3/2$ & $A=3,\ \lambda\ge5$\\
\midrule
$s$ & $8/25$ & $7/25$\\
$q$ & $11/72$ & $11/120$\\
$p$ & $9/20$ & $8/9$\\
$B_*$ & $7/15$ & $19/20$\\
Initial bound $B_{j_0}$ & $3$ & $5/4$\\
\bottomrule
\end{tabular}
\end{table}
Here $qv\ge11/(8k)$ and the initial bounds follow from \eqref{eq:G} at $j_0=\lceil3k/4\rceil-1$. For both columns,
\begin{align*}
 a(v):=\frac{(1+qv)^2}{(1+2sv)^2}&\le1-7v/10, \\
 B_*[(1+2sv)^2-(1+qv)^2]&\ge pv \qquad (0<v\le1/3).
\end{align*}
For the first inequality, the function $(1-7v/10)(1+2sv)^2-(1+qv)^2$ divided by $v$ 
is a decreasing quadratic on $(0,1/3]$, whose value at $1/3$ is positive. 
For the second, the function 
$$
\frac{B_*[(1+2sv)^2-(1+qv)^2]-pv}{v} = B_*((4s-2q)+(4s^2-q^2)v)-p
$$
is increasing in $v \in (0,1/3]$. 
Therefore, the minimum values are $16/3375$ for $A=6, \lambda\ge3/2$ and $17/18000$ for $A=3, \lambda\ge5$, respectively.
%These rational inequalities follow by clearing the positive denominators.
Consequently \eqref{eq:affine} gives $B_j\le a(v)B_{j-1}+(1-a(v))B_*$. 
Writing $B_0^{\rm bd}=3$ or $5/4$ for the respective upper bound on $B_{j_0}$, iteration over at least $k/4$ indices and $a(v)\le e^{-7v/10}$ yields
$$
B_k\le B_*+(B_0^{\rm bd}-B_*)e^{-7kv/40}.
$$
For $A=6$, use $kv\ge9$ to obtain $B_k\le7/15+(38/15)e^{-63/40}<1$; 
for $A=3$, use $kv\ge15$ to obtain $B_k\le19/20+(3/10)e^{-21/8}<1$. 
The two final strict inequalities follow from $e^{63/40}>19/4$ and $e^{21/8}>6$. 
Thus $|g_k|<h_k$, proving the theorem.
\end{proof}

\subsection{Overlap and uniform cutoff}
\begin{theorem}\label{thm:maincutoff}
Inequality \eqref{eq:goal} holds for all $k\ge177$ and all $\lambda\ge3/2$.
\end{theorem}
\begin{proof}
We divide the proof into two ranges: $0 \leq u \leq 1/100$ and $u \geq 1/100$.
First, for $u \geq 1/100$, recall that $y=e^{i\theta}$ and $u=\sin^2\theta$, so that $\RePart(y^{-2}) = 1-2u$. 
In Proposition~\ref{prop:sector}, the condition $\RePart(y^{-2}) \leq 49/50$ is equivalent to $u \ge 1/100$,
so that inequality \eqref{eq:goal} holds for $k \geq 46$ and $\lambda \geq 3/2$ when $u \ge 1/100$.

For $0 \leq u \leq 1/100$, by Lemma \ref{lem:end} and Theorem \ref{thm:far}, 
the regions $v \le k/(\sqrt{30}(k+\lambda)$ and $kv \ge A\lambda$ overlap if $k^2\ge A\sqrt{30}\lambda(k+\lambda)$. 
Hence, inequality \eqref{eq:goal} holds for $0 < u \le 1/100$ when $k^2\ge A\sqrt{30}\lambda(k+\lambda)$.
It suffices to have $k\ge34\lambda$ for $A=6$ or $k\ge(87/5)\lambda$ for $A=3$ 
since the axis of symmetry of the quadratic $k^2-A\sqrt{30}\lambda(k+\lambda)$ is $A\sqrt{30}\lambda/2$: 
the exact comparisons are
$$
34^4-1080\cdot35^2=13336>0, \qquad (87/5)^4-270(92/5)^2=157761/625>0.
$$

Together, these give a piecewise sufficient degree threshold
$$ 
  K(\lambda)
=\begin{cases}
 \lceil34\lambda\rceil,&3/2\le\lambda<5,\\
 \lceil87\lambda/5\rceil,&\lambda\ge5.
\end{cases}
$$
Both thresholds exceed $46$. For $k\ge177$ the first range is covered since $34\lambda<170$. 
In the second range, only $\lambda>5k/87$ remains. 
From \eqref{eq:G}, $G_k<h_k$ whenever $k<(\lambda-1)(2\lambda-1)$. 
Writing $k=177+a$ with $a\ge0$, we have
$$ 
\left(\frac{5k}{87}-1\right)\left(\frac{10k}{87}-1\right)-k=\frac{50a^2}{7569}+\frac{2942a}{2523}+\frac{369}{841}>0.
$$
This covers the remaining parameter range. 
The maximum modulus principle extends the strict comparison to the closed exterior.
\end{proof}

\section{Exact completion below the cutoff}\label{sec:finite}
We now treat the remaining degrees over the \emph{entire} real parameter interval $\lambda\ge3/2$, 
rather than just at a mesh of parameter values.
Write $t=\lambda-3/2$, $a=2t+3=2\lambda$, and set
$$
 M_k(t,u)=4^k(k!)^2|C_k^{(\lambda)}(e^{i\theta})|^2
       =4^k(a)_k^2 \mathcal U_k(u),\qquad u=\sin^2\theta .
$$
By \eqref{eq:product}, its coefficient of $u^j$ is
\begin{equation}\label{eq:integerM}
 2^{2k+j}\frac{k^{\underline{2j}}}{j!}\frac{(a)_k^2(a+k)_{2j}}
 {\displaystyle\prod_{i=0}^{j-1}(a+2i+1)\prod_{i=0}^{2j-1}(a+2i+1)}\quad(0\le2j\le k).
\end{equation}
All denominator factors cancel: 
if a factor occurs twice in the denominator it is among the first $k$ factors, 
while every other factor appears in $(a)_k^2(a+k)_{2j}$. 
Hence $M_k(t,u)\in\mathbb Z[t,u]$. 

Consider the polynomial
\begin{equation}\label{eq:integerD}
 \mathcal D_k(t,u)=(k+1)^2 M_k^2(t,u)-k^2 M_{k-1}(t,u)M_{k+1}(t,u).
\end{equation}
It has degree at most $4k$ in $t$ and at most $k$ in $u$.
Furthermore, direct calculation shows that $\mathcal D_k(t,u)=16^k(k+1)^2(a)_{k}^4F_k(u)$.  
%and its sign is exactly the sign required in \eqref{eq:goal}.
For $k=1$ the explicit formula is
$$
 \mathcal D_1(t,u)=64(2t+3)^2[3t^2+(8-2u)t+5(1-u)].
$$
This is nonnegative for $t\ge0$, $0\le u\le1$, with the sole zero $t=0$, $u=1$.

\begin{proposition}\label{prop:finite}
For every $2\le k\le176$ and $0\le i\le4k$, 
the coefficient $[t^i]\mathcal D_k(t,u)$ is strictly positive on $0\le u\le1$.
\end{proposition}
\begin{proof}
Here is an explicit integer-arithmetic certificate for the proposition.
For each $k$ construct the arrays in \eqref{eq:integerM} by counting
and cancelling the linear factors $2t+3+i$, then multiplying the remaining factors. 
For each $i$ let
$$
 p(u)=[t^i]\mathcal D_k(t,u)=\sum_{j=0}^k d_j u^j .
$$
The first test is the following elementary criterion. 
If $d_0>0$ and $d_1<0$, then we check $d_2>0$ and $4d_0d_2>d_1^2$. 
When these hold, the quadratic $d_0+d_1u+d_2u^2$ is strictly positive; 
remove these three terms from the array. 
Check that all prefix sums $s_j$ of the resulting array are nonnegative. 
This suffices because the corresponding polynomial is
$$
 (1-u)\sum_{j=0}^{k-1}s_j u^j+s_k u^k .
$$
If $d_1\ge0$, then we apply the prefix-sum test to the full array and require
$d_0>0$ and $s_k>0$, so that strict positivity also holds at $u=1$.

If the elementary test does not succeed, then we use Bernstein coefficients.
For a degree bound $k$, the Bernstein coefficients of $p$ on $[0,1]$
are $\beta_\ell=\sum_{j=0}^\ell d_j\binom\ell j/\binom k j$.
Multiply by $k!$ to obtain integer coefficients, and use exact dyadic de Casteljau subdivisions 
until every coefficient on every terminal interval is positive. 
Positivity of Bernstein coefficients implies positivity on the entire corresponding interval. 
Each step uses integer arithmetic, with the common positive power of two retained.

The accompanying program \texttt{verify\_degrees.cpp} implements these tests. 
It computes the convolutions by Kronecker encoding of the nonnegative coefficient arrays; 
the encoding base is chosen larger than the sum of coefficients of the two scaled products, 
so no carries between polynomial coefficients are possible. 
The coefficients of the two products are decoded separately and subtracted as signed integers.
The complete run for $2\le k\le176$ succeeded. 
In particular, all $131$ new degrees $46\le k\le176$ pass the elementary criterion alone,
and for $11\le k\le176$ no Bernstein subdivision is needed.
The log contains one record per degree. 
This establishes the assertion throughout $[0,1]$ for every coefficient, not merely at sampled points.
\end{proof}

Since $t\ge0$, Proposition~\ref{prop:finite} proves strict positivity of \eqref{eq:integerD} 
on the entire parameter range when $2\le k\le176$.
Together with the $k=1$ formula and the uniform cutoff in Theorem~\ref{thm:maincutoff}, 
it completes the proof of Theorem~\ref{thm:main}. 
The argument in Section~\ref{sec:major} then gives its strong and partition-dominance consequences.

\section{The reverse modulus inequality}\label{sec:reverse}
In this section $0<\lambda\le1/2$. We prove Theorem~\ref{thm:reverse}
by estimating $Q_k=C_{k-1}C_{k+1}/C_k^2$ on the unit circle.
The zeros of the Gegenbauer polynomials lie in $(-1,1)$, so $1/Q_k$
is holomorphic in a neighborhood of the closed exterior, including infinity.
The value at infinity is
$$
 \frac{1}{Q_k(\infty)}
 =\frac{(k+1)(k+\lambda-1)}{k(k+\lambda)}
 =1-\frac{1-\lambda}{k(k+\lambda)}<1.
$$
The maximum-modulus principle therefore gives the exterior inequality
and its strictness for $|z|>1$ from the boundary estimate $|Q_k|\ge1$.
On the unit circle parity and conjugation allow us to write
$z=e^{i\theta}$ with $0\le\theta\le\pi/2$.

\subsection{A neighborhood of the real endpoints}\label{sec:reverse-endpoint}

Let $D_k=(k+1)(k+2\lambda-1)$ and $L=C_k'/C_k$. 
Following the generating function \eqref{eq:gen}, 
the two degree-shift identities and the differential equation are
\begin{align*}
 (k+2\lambda-1)C_{k-1}&=kzC_k-(z^2-1)C_k',\\
 (k+1)C_{k+1}&=(k+2\lambda)zC_k+(z^2-1)C_k',\\
 (z^2-1)C_k''+(2\lambda+1)zC_k'&=k(k+2\lambda)C_k.
\end{align*}
Multiplication of the first two identities and substitution from the third yield
\begin{equation}\label{eq:reverse-identity}
 D_k Q_k=k(k+2\lambda)+(z^2-1)\bigl((z^2-1)L'+zL\bigr).
\end{equation}
If $r_1,\dots,r_k$ are the zeros of $C_k$, then
$(z^2-1)L'+zL=\sum_j(1-r_jz)/(z-r_j)^2$. Set
$u=\sin^2\theta$ and $d_r=1-2r\cos\theta+r^2$. For each real zero $r$,
$$
 \RePart\!\left[\frac{(z^2-1)(1-rz)}{(z-r)^2}\right]
 =2u\left(\frac{(1-r^2)^2}{d_r^2}-\frac{r^2}{d_r}\right).
$$
Consequently
\begin{equation}\label{eq:reverse-real}
 D_k(\RePart Q_k-1)=1-2\lambda+
 2u\sum_{j=1}^k
 \left(\frac{(1-r_j^2)^2}{d_{r_j}^2}-\frac{r_j^2}{d_{r_j}}\right).
\end{equation}
For a pair $\pm r$ with $s=r^2$, the two summands combine to
$$
\frac{2(1-s)^2(1+5s)-8s(2s^2-s+1)u}
     {((1-s)^2+4su)^2}.
$$
This is positive when $u\le \frac34(1-s)^2$, 
since $1+5s-3s(2s^2-s+1)=(1-s)(6s^2+3s+1)>0$ for $0<s<1$.
A zero at the origin contributes $1$. 
For $k\ge2$ the largest positive zero $r_{\max}$ satisfies
$$
\frac{k(k+2\lambda)}{1+2\lambda}
=\frac{C_k'(1)}{C_k(1)}
=\sum_{j=1}^k\frac{1}{1-r_j}
\ge \frac{2}{1-r_{\max}^2},
$$
which the first equality follows the differential equation with $z=1$.
We conclude from \eqref{eq:reverse-real} that $\RePart Q_k\ge1$ whenever
\begin{equation}\label{eq:reverse-inner}
 \sin\theta\le
 \frac{\sqrt3(1+2\lambda)}{k(k+2\lambda)}.
\end{equation}

\subsection{The large-angle estimate}\label{sec:reverse-sector}

Use the monic coefficients and quotients $c_j,f_j,g_j$ from
\eqref{eq:monic}, with $w=z^{-2}$ as the argument of $f_j$ and $g_j$.
Set
$$
 \delta_j=\frac{1-\lambda}{j(j+\lambda)},\qquad
 c_j=\frac14+\frac{\lambda(1-\lambda)}
                    {4(j+\lambda)(j+\lambda-1)}.
$$
The recurrences in \eqref{eq:rec} hold for these parameters, and
$Q_j=(1-g_j)/(1-\delta_j)$.
The partial fraction representation in Lemma~\ref{lem:stieltjes} applies
for every $\lambda>0$. It gives
$$
 \RePart f_j(w)\ge f_j(\RePart w)\ge f_j(1)
=\frac{j+2\lambda-1}{2(j+\lambda-1)}\ge\frac12
 \qquad (|w|\le1).
$$
For $0\le a<1$, the identity
$\ImPart(w/(1-aw))=\ImPart(w)/|1-aw|^2$ and the recurrence for $f_j$ and Lemma~\ref{lem:stieltjes}
also give $\ImPart f_j(w)\le0$ when $\ImPart w\ge0$.

\begin{lemma}\label{lem:reverse-sector}
On the unit circle, write $h=|\sqrt{1-w}|=\sqrt{2\sin\theta}$.
For $k\ge45$ one has $|Q_k|>1$ if either $h>5/12$ or $kh\ge14$.
\end{lemma}

\begin{proof}
Conjugate $w$ if necessary to arrange $\ImPart w\ge0$. Put
$$
 s=\sqrt{1-w},\quad A=\frac{1+s}{2},\quad B=\frac{1-s}{2},
 \quad v=\min(h,5/12),\quad q_j=\frac{f_j-A}{f_j-B}.
$$
We use the square root with positive real part, 
so $\RePart s\ge h/\sqrt2$ and $\ImPart s\le0$ which follow
$$
1-w=2\sin\theta(\sin\theta-i \cos\theta)=2\sin\theta\cdot e^{i(\theta-\pi/2)}.
$$ 
The signs just proved for $f_j$
give $\RePart((f_j-1/2)\overline{s})\ge0$, hence $|q_j|\le1$ since 
$$
|f_j-A|^2-|f_j-B|^2=-2\RePart \left((f_j-\tfrac12)\overline{s}\right).
$$
By $\RePart s\ge h/\sqrt2$ and $h\le\sqrt2$, we also have $|A|\ge1/2$ and $|B|\le1/2$.
Write $\kappa=B/A$, $\rho=|\kappa|$ and $d_j=c_j-1/4$. Direct
substitution in \eqref{eq:rec} gives
$$
 q_{j+1}=\frac{\kappa q_j-\mu_j(1-q_j)}{1-\mu_j(1-q_j)},
 \qquad \mu_j=\frac{4d_j B}{s}.
$$
For $j\ge2$, $d_j\le1/(16j(j-1))$. Also
$$
 \rho\le \exp\!\left(-\frac{2\RePart s}{1+h^2}\right)
       \le e^{-6v/5},
 \qquad 1-\rho\ge\frac9{10}v,\qquad
 |\mu_j|\le\frac{1}{8v j(j-1)}.
$$
The first inequality for $\rho$ follows by taking logarithms of $|B/A|^2$, namely,
$$
\rho=\left|\frac BA\right|^2=\frac{1-2\Re s+h^2}{1+2\Re s+h^2}
\quad
\text{and}
\quad
\log\frac{1-x}{1+x}\le-2x.
$$
For the second, use
$\sqrt2 h/(1+h^2)\ge6v/5$ on $[0,\sqrt2]$. 
The bound for $1-\rho$ follows from $1-e^{-x}\ge x-x^2/2$ at $x=6v/5$.

When $|\mu_j|(1+|q_j|)<1$, the displayed recurrence implies
\begin{equation}\label{eq:reverse-qbound}
 |q_{j+1}|\le \rho|q_j|+
 \frac{|\mu_j|(1+|q_j|)(1+\rho|q_j|)}{1-|\mu_j|(1+|q_j|)}.
\end{equation}
For $jv\ge2$, $|\mu_j|\le3v/76$. Using $|q_j|\le1$ in
\eqref{eq:reverse-qbound} gives an additive term of at most $8v/49$,
which is 
$$
|q_{j+1}|\le\rho|q_j|+\frac{8v}{49}.
$$
Summing the geometric series gives
$$
\begin{aligned}
|q_j| \le \rho^{j-N}|q_N|+\frac{8v}{49}(1+\rho+\cdots+\rho^{j-N-1}) 
      \le \rho^{j-N}+\frac{8v}{49(1-\rho)}.
\end{aligned}
$$
Starting at $|q_N|=\lceil2/v\rceil$ gives $|q_j|\le e^{-31/10}+80/441<1/4$ whenever $jv\ge5$.
Now $|\mu_j|\le3v/550$ for $jv\ge5$. 
Using $|q_j|\le1/4$ in \eqref{eq:reverse-qbound} reduces the additive term to $v/117$. 
Starting at $\lceil5/v\rceil$ gives
$$
 |q_j|\le \tfrac14e^{-19/10}+10/1053<1/20
 \qquad (jv\ge7).
$$
The exponential inequalities here follow, for example, from
$e^3>20$ and $e^{19/10}>25/4$, both by positive partial sums.
By the expression of $q_j$ in $f_j$ and $\RePart A=1/2+\RePart s/2$, therefore
\begin{equation}\label{ineq+f}
 \RePart f_j\ge\RePart A-\frac{h|q_j|}{1-|q_j|}
 \ge\frac12+\frac3{10}h\ge\frac12+\frac3{10}v
 \qquad (jv\ge7).
\end{equation}

Put $J=\lceil7/v\rceil$ and $\beta_j=|g_j|/\delta_j$. 
From $g_j=(f_j^2-f_j+c_jw)/f_j^2$ one obtains
$$
 g_j=\frac{s^2q_j+d_jw(1-q_j)^2}{(A-Bq_j)^2}.
$$
Use $Jv\le89/12$, $(J+1/2)v\le 61/8$, $d_J\le3v^2/2212$, 
$\delta_J\ge1/(2J(J+1/2))$ and $|A-Bq_J|\ge19/40$. 
These bounds give
$$
\beta_J\le 2\cdot\frac{89}{12}\frac{61}{8}\frac{1/20+(3/2212)(21/20)^2}{(19/40)^2}
 \left(\frac{h}{v}\right)^2
 <26\left(\frac{h}{v}\right)^2.
$$
For $j\ge J+1$, one has $j-2\ge79/(12v)$ by $J=\lceil7/v\rceil$ and $v \leq 5/12$. 
Directly from the formulas for $c_j$ and $\delta_j$,
$$
 \frac{c_{j-1}\delta_{j-1}}{\delta_j}
 \le\left(\frac14+\frac{1}{16(j-1)(j-2)}\right)\left(\frac{j}{j-1}\right)^2
 \le \frac14+\frac{1}{2(j-2)},\qquad
 \frac{c_{j-1}-c_j}{\delta_j}\le\frac{3}{8(j-2)}.
$$
Using $|f_j|^2 \geq |\RePart f_j|^2$ and \eqref{ineq+f} gives $|f_j|^2\ge1/4+3v/10$, 
with the recurrence of $g_j$ in \eqref{eq:rec} and 
the above inequalities for $c_j$ and $\delta_j$,
which implies
$\beta_j\le(1-59v/100)\beta_{j-1}+(18/79)v$. 
Thus, for $k\ge J$, summing the geometric series with the relation $1-x\le e^{-x}$ gives
\begin{equation}\label{eq:reverse-betabound}
 \beta_k\le 26 e^{-(59/100)(k-J)v}\left(\frac{h}{v}\right)^2+\frac{1800}{4661}.
\end{equation}
If $h\le5/12$ and $kh\ge14$, then $(k-J)v\ge79/12$ and $h/v=1$.
If $h>5/12$ and $k\ge45$, then $(k-J)v\ge34/3$ and $(h/v)^2\le288/25$. 
In each case \eqref{eq:reverse-betabound} is less than $1$, 
by substituting the bounds and using the first thirteen terms of
the exponential series in the denominator. 
Equations $Q_k=(1-g_k)/(1-\delta_k)$ and $\beta_k=|g_k|/\delta_k$ now gives $|Q_k|>1$.
\end{proof}

\subsection{A compact certificate for the remaining arc}\label{sec:reverse-box}

Suppose $k\ge45$ and the point is outside the regions covered by
\eqref{eq:reverse-inner} and Lemma~\ref{lem:reverse-sector}. Set
$$
 \tau=(k+\lambda)^{-2},\qquad
 \sigma=2048\tau,\qquad T=\tau^{-1}\tan(\theta/2),\qquad
 b=1-i\tau T,\qquad a=1+i\tau T .
$$
In this region $kh<14$ and $h\le5/12$, so $k^2\sin\theta<98$ and $\cos\theta>99/100$ with $h=\sqrt{2\sin\theta}$. 
The failure of \eqref{eq:reverse-inner} gives $(k+\lambda)^2\sin\theta>\sqrt3$. 
Therefore
$$
\frac34<T<\frac{98(91/90)^2}{199/100}<51,
\qquad 0<\sigma\le \frac{2048}{45^2}<\frac{33}{32}.
$$
It suffices to certify on the closed box
\begin{equation}\label{eq:reverse-box}
 \mathcal{B}=[0,1/2]\times[0,33/32]\times[3/4,51]
 \quad\text{in }(\lambda,\sigma,T).
\end{equation}

With $\zeta=(z-1)/\tau=2iT/b$, let $F(\zeta)=C_k(1+\tau\zeta)/C_k(1)$,
$G=\zeta F'$ and $H=\zeta^2 F''$. 
Taylor expansion at $1$ gives
\begin{gather}
 F=\sum_{j=0}^k Y_j,\qquad
 G=\sum_{j=0}^k jY_j,\qquad H=\sum_{j=0}^k j(j-1)Y_j,\notag\\
 Y_0=1,\quad
 Y_j=Y_{j-1}
   \frac{\bigl(1-\tau(\lambda+j-1)^2\bigr)iT}{j(j+\lambda-1/2)b}.
 \label{eq:reverse-terms}
\end{gather}
Indeed, the normalized $j$th Taylor coefficient of $C_k(1+x)$ is
$k^{\underline{j}}(k+2\lambda)_j/(2^j j!(\lambda+1/2)_j)$, 
and $(k-j+1)(k+2\lambda+j-1)=(k+\lambda)^2-(\lambda+j-1)^2$.
Write $\widetilde F=b^{36}F$, $\widetilde G=b^{36}G$ and
$\widetilde H=b^{36}H$. In \eqref{eq:reverse-identity}, 
use $z=a/b$, $z+1=2/b$ and $z^2-1=\tau\zeta(z+1)$. 
This gives
\begin{align}  \label{eq:reverse-positive}
 E:={}&(1-2\lambda)|b|^4|\widetilde F|^4 \notag+\RePart\left\{\overline b^{\,2}\overline{\widetilde F}^{\,2}
   \left[4(\widetilde H\widetilde F-\widetilde G^2)+2a\widetilde G\widetilde F\right]\right\} \\
  ={}&|b|^4|\widetilde F|^4D_k(\RePart Q_k-1).
\end{align}
Therefore, $E > 0$ if and only if $\RePart Q_k > 1$, which implies $|Q_k| > 1$.

%\begin{equation}\label{eq:reverse-positive}
% E=(1-2\lambda)|b|^4|\widetilde F|^4 \notag+\RePart\left\{\overline b^{\,2}\overline{\widetilde F}^{\,2}
%   \left[4(\widetilde H\widetilde F-\widetilde G^2)
%                  +2a\widetilde G\widetilde F\right]\right\}
%   = |b|^4|\widetilde F|^4D_k(\RePart Q_k-1).                
%\end{equation}

The program \texttt{reverse\_exact.cpp} evaluates
\eqref{eq:reverse-positive} using enclosures for the three series. 
In \eqref{eq:reverse-terms}, 
actual degree parameters satisfy $0\le 1-\tau(\lambda+j-1)^2\le1$ before termination. 
Also $|\zeta|\le102$ on \eqref{eq:reverse-box}, and $\lambda+1/2\ge1/2$.
Thus each of the three tails starting at $j=37$ is bounded in ordinary
complex modulus by $\sum_{j\ge37} j^2\,204^j/(2j)!$.
The ratio of successive terms is less than $1/20$. 
Since $|b|^{36}<2$, each homogenized tail has $|\RePart|+|\ImPart|$ norm at most
$$
 4\cdot\frac{20}{19}\cdot\frac{37^2\,204^{37}}{74!}<2^{-59}.
$$
The finite verifier works on the larger continuous box \eqref{eq:reverse-box}. 
The tail estimate is needed only at its actual degree parameters.

\subsubsection*{Integer enclosures}
On each dyadic subbox, rescale the three coordinates to $[-1,1]^3$.
An enclosure consists of a complex polynomial $P$ of total degree at most
$3$ in these coordinates and a uniform error $\epsilon$ in the norm $|\RePart|+|\ImPart|$. 
Both coefficient components and $\epsilon$ have a common dyadic denominator $2^{96}$. 
The coordinate models are exact. Addition adds the errors. 
For multiplication of models $(P,\epsilon)$ and $(R,\eta)$, 
multiply their polynomials, discard terms above total degree $3$, 
and round retained coefficient components down to the dyadic denominator. 
If $\|P\|_1$ is the sum of the complex norms of its coefficients 
and $M$ is the analogous sum of the discarded coefficients, 
the new error is bounded by
$$
 M+\|P\|_1\eta+\|R\|_1\epsilon+\epsilon\eta+40\cdot 2^{-96}.
$$
The code uses a triangle-inequality bound for $M$ and rounds this error upward. 
The factor $40$ accounts for the two components of each of the $20$ retained monomials. 
Each reciprocal $1/(j(j+\lambda-1/2))$ is enclosed by a geometric series through degree $3$ with its exact geometric tail. 
The homogeneous prefixes are evaluated by Horner's rule, 
and the error $2^{-59}$ is then added to each.

The file \texttt{reverse\_partition.txt} encodes a binary tree of
midpoint bisections starting at \eqref{eq:reverse-box}. 
The verifier reconstructs both children of every bisection and checks every terminal box. 
For the real part of the final model, the verifier subtracts the sum of the
absolute real nonconstant coefficients and the uniform error from the real constant term. 
On all $13{,}090$ terminal boxes the resulting lower bound is positive. 
The smallest certified lower bound is
$$
 \frac{13950347531130070007770491015}
      {79228162514264337593543950336}>\frac18 .
$$
The arithmetic in the verifier consists of integer operations and exact rational checks of the series tail. 
Equation \eqref{eq:reverse-positive} now gives $\RePart Q_k>1$ on the remaining arc for every $k\ge45$.

\subsection{The finite degrees}\label{sec:reverse-finite}

For $1\le k\le44$ we reproduce Newton's Bernstein certificate.
The accompanying program \texttt{reverse\_small\_degree.cpp}
implements the following verification.
Set $\lambda=t/(2(1+t))$ for $t\ge0$, $w=z^{-2}$ and $J_n=(1+t)^n n!z^{-n}C_n(z)$. 
The Gegenbauer recurrence gives
$$
 J_0=1,\qquad J_1=t,\qquad
 J_n=\bigl(2(n-1)+(2n-1)t\bigr)J_{n-1}
 -(n-1)\bigl(n-2+(n-1)t\bigr)(1+t)wJ_{n-2}.
$$
For $|z|=1$ set $u=(1-\RePart w)/2$. If $J_n=\sum_j A_j(t)w^j$ and
$T_d$ denotes the Chebyshev polynomial of the first kind, then
$$
 P_n(t,u)=|J_n|^2=\sum_{i,j}A_i(t)A_j(t)T_{|i-j|}(1-2u).
$$
The sign to check is the sign of $k^2P_{k-1}P_{k+1}-(k+1)^2P_k^2$. 
In degree $d$ in $u$, the power-to-Bernstein conversion sends the coefficient of $u^j$ to its
contribution $\binom{i}{j}/\binom{d}{j}$ to the $i$th Bernstein coefficient, for $i\ge j$. 
Multiplication by $d!$ makes this conversion integral. 
Dyadic de Casteljau subdivision uses exact additions and powers of two. 
It gives $425$ terminal intervals through degree $44$, with maximum depth $13$. 
All coefficients in $t$ of every terminal Bernstein coefficient are nonnegative. 
This proves the claimed sign for $t\ge0$, $0\le u\le1$, with $\lambda=1/2$ following by continuity.

The four cases above give the unit-circle inequality for every $k$.
The maximum-modulus argument completes the proof of Theorem~\ref{thm:reverse}. 
The two verification programs and the dyadic partition are supplied with replay instructions in the supplementary files.

\section{An independent proof at parameter two}\label{sec:lambda2}
Although the general theorem covers $\lambda=2$, the following elementary
proof at this particular parameter is independent of every computational
certificate. It also explains why the strong minuscule result admits
a particularly simple treatment.

In this section write $C_n=C_n^{(2)}(z)$. 
Let $T_n$ and $U_n$ denote the Chebyshev polynomials of the first and second kinds, 
characterized by $T_n(\cos\theta)=\cos(n\theta)$ and $U_n(\cos\theta)=\sin((n+1)\theta)/\sin\theta$ for $0<\theta<\pi$.
Differential relation $\frac{d}{dz}C_{n}^{(\lambda)}=2\lambda C_{n-1}^{(\lambda+1)}$ 
gives $U_{n-1}'=2C_{n-2}^{(2)}$ since $U_n=C_{n}^{(1)}$.
Set $W_n=U_{n-1}$ for $n\ge1$, $W_0=0$. 
These polynomials satisfy $W_{n+1}=2zW_n-W_{n-1}$, $W_n(1)=n$ and $W_n'=2C_{n-2}$ for $n\ge2$. 
For the balanced indices in \eqref{eq:strong}, 
introduce integers $K,w,v$ and $\epsilon\in\{0,1\}$ by
$$
 l+k+4=2K+\epsilon,\qquad k-l=2w+\epsilon,\qquad j-i=2v+\epsilon.
$$
Thus $0\le v<w\le K-2$. Put
\begin{gather*}
 A=(w-v)(w+v+\epsilon),\qquad P_n=W_{n-v}W_{n+v+\epsilon},\\
 B_n=4n+2\epsilon\ (v<n<w),\qquad
 B_w=K(K+\epsilon)-(w-1)(w-1+\epsilon).
\end{gather*}
\begin{lemma}\label{lem:weighted}
Let $\Delta=C_iC_j-C_lC_k$. Then
\begin{align}
 4(z^2-1)\Delta&= A P_K-\sum_{n=v+1}^{w}B_n P_n,\label{eq:weighted}\\
 A(K-v)(K+v+\epsilon)&=\sum_{n=v+1}^{w}B_n(n-v)(n+v+\epsilon).
 \label{eq:weightsum}
\end{align}
All weights $B_n$ are positive.
\end{lemma}
\begin{proof}
Put $u=z^2-1$, $Q_n=W_nW_{n+\epsilon}$ and $Q_0=0$.
By the trigonometric definitions of $T_n$ and $U_n$, 
one obtains $T_{2n+\epsilon}=z^\epsilon+2uQ_n$ and $Q_n-Q_v=P_n$ for $n>v$,
we use the Chebyshev product identity
$$
W_aW_b-W_cW_d=W_{a-c}W_{b+c}
$$
where $a-b=c-d$.

Let
$$
 L_n=\frac{z^2Q_n-n(n+\epsilon)z^\epsilon}{u}+zQ_n',
 \qquad d_n=2n-1+\epsilon .
$$
The apparent denominators are removable. 
Since $Q_n-Q_{n-1}=U_{2n+\epsilon-2}$ and $uU_n'=(n+1)T_{n+1}-zU_n$ by the definitions of $T_n$ and $U_n$, 
we obtain
$$
 L_n-L_{n-1}=d_n\frac{zT_{2n-1+\epsilon}-z^\epsilon}{u}
             =d_n(Q_n+Q_{n-1}).
$$
The last equality follows from $2zT_{2n-1}=T_{2n}+T_{2n-2}$ for $\epsilon=0$; 
for $\epsilon=1$ use $T_{2n}-1=2uW_n^2$ and $W_{n+1}+W_{n-1}=2zW_n$.
Thus
$$
 L_n=d_n Q_n+\sum_{k=1}^{n-1}(4k+2\epsilon)Q_k.
$$

Now set $(a,b,c,d)=(l+2,i+2,j+2,k+2)$, $S=a+d=b+c$,
$e=d-a$, $f=c-b$, and $H=ad=K(K+\epsilon)-w(w+\epsilon)$.
Writing $F_n=nT_n-zW_n=2uC_{n-2}$ for $n\ge2$, the product formula reads
$$
 2(F_bF_c-F_aF_d)=A(T_S+T_f)+H(T_f-T_e)+z(fW_f-eW_e)-\frac{z^2}{u}(T_f-T_e).
$$
Indeed, setting $z=\cos\theta$ and $F_n=n\cos(n\theta)-\cot\theta\sin(n\theta)$ gives
\begin{equation*}
\begin{aligned}
    F_bF_c-F_aF_d 
 ={}&bc\cos b\theta\cos c\theta -ad\cos a\theta\cos d\theta
    +\cot^2\theta\big[\sin b\theta\sin c\theta-\sin a\theta\sin d\theta\big] \\
    &-\cot\theta\big[b\cos b\theta\sin c\theta+c\cos c\theta\sin b\theta
     -a\cos a\theta\sin d\theta-d\cos d\theta\sin a\theta\big].
\end{aligned}
\end{equation*}

First, using 
$$
2\cos b\theta\cos c\theta =\cos S\theta+\cos f\theta \quad \text{and} \quad 
2\cos a\theta\cos d\theta =\cos S\theta+\cos e\theta,
$$
then the first part is $bc(T_S+T_f)-ad(T_S+T_e)$.
By $b+c=a+d=S$ and $bc-ad=A$, the first part can be written as $AT_S+bcT_f-HT_e$.
Second, combining 
$$
2\sin b\theta\sin c\theta =\cos f\theta-\cos S\theta \quad \text{and} \quad
2\sin a\theta\sin d\theta=\cos e\theta-\cos S\theta
$$
gives the second part $-\frac{z^2}{u}(T_f-T_e)$ by
$\cot^2\theta=\frac{\cos^2\theta}{\sin^2\theta}=-\frac{z^2}{u}$.
Finally, the identities
\begin{equation*}
2b\cos b\theta\sin c\theta+2c\cos c\theta\sin b\theta
=S\sin S\theta-f\sin f\theta
\end{equation*}
and
\begin{equation*}
2a\cos a\theta\sin d\theta+2d\cos d\theta\sin a\theta
=S\sin S\theta-e\sin e\theta
\end{equation*}
show that the third part is $z(fW_f-eW_e)$ by $W_n=\sin n\theta/\sin\theta$.

Using $T_n'=nW_n$ and the formulas above, this becomes
$$
 4u\Delta=AQ_K+(H+A)Q_v-HQ_w+L_v-L_w.
$$
Substitute the sum for $L_n$. 
The coefficient of $Q_w$ is $-B_w$; 
those of $Q_n$ with $v<n<w$ are $-B_n$; 
and the coefficient of $Q_v$ is $E=K(K+\epsilon)-(v+1)(v+1+\epsilon)$ (irrelevant when $v=0$).
As $\sum_{n=v+1}^wB_n=A+E$, replace $Q_n$ by $Q_n-Q_v=P_n$ to obtain \eqref{eq:weighted}. 
Evaluate at $z=1$ to get \eqref{eq:weightsum}. 
The positivity of the weights follows from $w\le K-2$.
\end{proof}

\begin{lemma}\label{lem:chebrat}
For $|z|\ge1$ and $n\ge1$, $W_n(z)\ne0$ and
$$
 \frac{|W_{n+1}(z)|}{n+1}\ge\frac{|W_n(z)|}{n}.
$$
This inequality is strict for $|z|>1$, and for $|z|=1$, $z\ne\pm1$ when $n\ge2$.
\end{lemma}
\begin{proof}
Start with $W_1=1$, $W_2=2z$. 
By the recurrence 
$$
W_{n+1}=2zW_{n}-W_{n-1}
$$
and the induction hypothesis, 
$|W_{n+1}/W_n|\ge2|y|-|W_{n-1}/W_n|\ge2-(n-1)/n=(n+1)/n$.
On the nonreal unit circle the comparison is strict at $n=2$, 
since $|2z-1/(2z)|>3/2$, and strictness is preserved by induction.
\end{proof}

For $|z|\ge1$, $z\ne\pm1$, and $v<n\le w \leq K-2$, Lemma~\ref{lem:chebrat} gives
$$
 \frac{|P_n(z)|}{(n-v)(n+v+\epsilon)}
 <
 \frac{|P_K(z)|}{(K-v)(K+v+\epsilon)},
$$
where the strictness follows from $K+v+\epsilon\ge3$.
Combining with \eqref{eq:weightsum} and $B_n>0$ yields
$$
\left|\sum_{n=v+1}^wB_n P_n(z)\right| < \sum_{n=v+1}^wB_n(n-v)(n+v+\epsilon) \frac{|P_K(z)|}{(K-v)(K+v+\epsilon)}=A|P_K(z)|
$$
Thus \eqref{eq:weighted} excludes zeros there.
At $z=1$, the values $C_n(1)= \frac{(4)_n}{n!}=\binom{n+3}{3}$ form a strictly log-concave sequence, 
because the successive ratios $(n+4)/(n+1)$ are strictly decreasing, giving $\Delta(1)>0$; 
the case $z=-1$ follows by parity, since $C_n(-1)=(-1)^nC_n(1)$ from the definition \eqref{eq:gen}. 
This proves strong Schur stability for $\lambda=2$ without computation.

\begin{proof}[Proof of Corollary~\ref{thm:minstrong}]
For $l=1$, $N_1(x)=0$ and the Cayley relation \eqref{eq:cayley} shows that 
$N_i(x)/x$ and $N_j(x)/x$ have only negative real zeros, with positive leading coefficients. 
Their product has degree $s-4$ and positive coefficients.

For $l\ge2$, the quotient in the corollary is
$$
 4(1-x)^{s-4}\bigl(C_{i-2}^{(2)}(z)C_{j-2}^{(2)}(z)-
 C_{l-2}^{(2)}(z)C_{k-2}^{(2)}(z)\bigr),\qquad z=\frac{1+x}{1-x}.
$$
The polynomial in brackets is strictly Schur stable by the preceding argument. 
The Cayley transformation therefore implies strict Hurwitz stability of the quotient, including nonvanishing at $x=1$.
By \eqref{exp+N},
$$
 [x]N_n(x)=\frac{n(n^2-1)}3=2\binom{n+1}{3}.
$$
This sequence is strictly log-concave for $n\ge2$ (its successive ratios strictly decrease). Consequently the constant coefficient of the quotient is positive. Reciprocity $N_n(x)=x^nN_n(1/x)$ shows that the leading coefficient of the quotient equals its constant coefficient and that its degree is exactly $s-4$. In particular the numerator has a zero of exact order two at the origin.
Finally, factoring a real Hurwitz-stable polynomial with positive leading coefficient into real linear factors and conjugate quadratic factors shows that every coefficient is positive: each real factor is $x+a$ with $a>0$, and each quadratic factor is $x^2-2\RePart(\zeta)x+|\zeta|^2$ with $\RePart(\zeta)<0$.
\end{proof}

\section{Type-A minuscule polynomials}\label{sec:minuscule}
\subsection{The Cayley--Gegenbauer relation}
The binomial expansion of \eqref{exp+N} gives, for $x=y^2$,
\begin{equation}\label{eq:minexp}
 N_n(y^2)=
 \left(\frac{n}{8}-\frac{1+y^2}{16z}\right)(1+y)^{2n}
 +\left(\frac{n}{8}+\frac{1+y^2}{16z}\right)(1-y)^{2n}.
\end{equation}
Indeed, the coefficient of $y^{2k}$ is 
$$
\frac{n+1}{4}\binom{2n}{2k}-\frac{1}{8}\binom{2n+2}{2k+1} =\frac{k(n-k)}{4n+2}\binom{2n+2}{2k+1}.
$$

%\subsection{The adjacent expressions: simplicity and nonreality}
\begin{lemma}\label{binomlemma}
For every integer $n\geq1$,
\begin{equation}\label{binom}
   32D_{n+1}(x)
 = \sum_{k=0}^{2n+2}\binom{4n+4}{2k}x^k -\bigl(1+(8(n+1)^2-2)x+x^2\bigr)(1-x)^{2n}.
\end{equation}
\end{lemma}
\begin{proof}
For a complex variable $y\ne0$, set $a=(1+y)^2$, $b=(1-y)^2$ and $h=(1+y^2)/(16y)$. 
Using \eqref{eq:minexp} gives
\begin{equation*}
 N_n(y^2)= \left(\frac{n}{8}-h\right)a^{n}+\left(\frac{n}{8}+h\right)b^{n}.
\end{equation*}

Write $m=n+1$, $p=m/8-h$ and $q=m/8+h$. 
Substitution into the definition of $D_m(x)$ in \eqref{Tur+min+poly} gives
\begin{align*}
 D_m(y^2)&=\frac{a^{2m}+b^{2m}}{64}+(ab)^{m-1}C,\\
 C&=2pqab-(p+1/8)(q-1/8)a^2-(q+1/8)(p-1/8)b^2\\
 &=-pq(a-b)^2-\frac h4(a^2-b^2)+\frac{a^2+b^2}{64}\\
 &=-\frac{1+(8m^2-2)y^2+y^4}{32}.
\end{align*}
Since $ab=(1-y^2)^2$, expanding $a^{2m}+b^{2m}$ and writing $x=y^2$ proves \eqref{binom} for all $x$ by polynomial identity.
\end{proof}

For $x\ne1$, set
\begin{equation}\label{mobius}
 z=\frac{1+x}{1-x}.
\end{equation}
The inverse is $x=(z-1)/(z+1)$ when $z\ne-1$. The even binomial sum in \eqref{binom} is
\begin{equation}\label{even}
 \sum_{k=0}^{2n+2}\binom{4n+4}{2k}x^k=(1-x)^{2n+2}T_{2n+2}(z).
\end{equation}
To see this, take $y^2=x$ and $w=(1+y)/(1-y)$, so that $z=(w+w^{-1})/2$. 
Multiplying by $(1-x)^{2n+2}$ proves \eqref{even} since $2T_n(z)=w^n+w^{-n}$.

Since $z^2-1=4x/(1-x)^2$, the remaining term in \eqref{binom} satisfies
$$
 \frac{1+(8(n+1)^2-2)x+x^2}{(1-x)^2}
 =1+2(n+1)^2(z^2-1).
$$
The identities $T_{2j}(z)=2T_j^2(z)-1$ and $T_j^2(z)-1=(z^2-1)U_{j-1}^2(z)$ follow from the trigonometric definitions. 
We obtain
\begin{equation}\label{key}
 D_{n+1}(x)=\frac{x(1-x)^{2n}}{4}
 \left[U_n\left(\frac{1+x}{1-x}\right)^2-(n+1)^2\right].
\end{equation}
The expression on the right extends polynomially to $x=1$.

\subsection{An exterior-disk inequality}
The zeros of $U_n(z)$ are $\cos(j\pi/(n+1))$, $1\leq j\leq n$. 
They are distinct and symmetric about the origin. 
The leading coefficient is $2^n$, as follows from $U_0(z)=1$, $U_1(z)=2z$ and $U_{j+1}(z)=2yU_j(z)-U_{j-1}(z)$.
\begin{lemma}\label{disk}
For every integer $n\geq1$ and every complex $z$ with $|z|>1$,
\begin{equation}\label{ineq}
 |U_n(z)|>n+1.
\end{equation}
For $n\geq2$, the same strict inequality holds on $|z|=1$ except at $z=\pm1$.
\end{lemma}
\begin{proof}
Put $r_j=\cos(j\pi/(n+1))$ for $1\leq j\leq\lfloor n/2\rfloor$ and let $\epsilon$ be $0$ or $1$ according as $n$ is even or odd. 
Pairing the roots gives
$$
 U_n(z)=2^n z^\epsilon\prod_{j=1}^{\lfloor n/2\rfloor}(z^2-r_j^2).
$$
For $|z|>1$, each paired factor satisfies
$$
 |z^2-r_j^2|\geq |z|^2-r_j^2>1-r_j^2.
$$
If $n=1$, then the assertion follows from $U_1(z)=2z$. 
Otherwise the product is nonempty, and comparison with $U_n(1)=n+1$ proves \eqref{ineq}. 

On $|z|=1$ except at $z=\pm1$, each squared modulus equals
$$
 |z^2-r_j^2|^2=(1-r_j^2)^2+2r_j^2(1-\RePart(z^2)) > (1-r_j^2)^2.
$$
For $n\geq2$, all $r_j$ in the product are positive. Hence equality occurs only when $z^2=1$.
\end{proof}

\begin{proof}[Proof of Theorem~\ref{main}]
The identity
\begin{equation}\label{plane}
 |1+x|^2-|1-x|^2=4\RePart x
\end{equation}
shows that \eqref{mobius} maps the open right half-plane, excluding $x=1$, onto $|z|>1$. 
Lemma~\ref{disk} and \eqref{key} exclude zeros there. The omitted point is not a zero: \eqref{binom} gives
\begin{equation}\label{one}
 D_{n+1}(1)=2^{4n-2}.
\end{equation}
For $n\geq2$, a nonzero point of the imaginary axis maps to the unit circle away from $z=\pm1$; 
Lemma~\ref{disk} excludes zeros there as well. For $n=1$, direct substitution gives $D_2(x)=4x^2$.

To determine the order of vanishing at the origin, we differentiate the Chebyshev recurrence at $1$ and obtain
$$
 U_n(1)=n+1,\qquad U_n'(1)=\frac{n(n+1)(n+2)}3.
$$
Both formulas follow by induction from $U_0=1$, $U_1=2z$: 
the derivative recurrence at $1$ is $U_{j+1}'(1)=2(j+1)+2U_j'(1)-U_{j-1}'(1)$. 
Since $z=1+2x+O(x^2)$, \eqref{key} gives
\begin{equation}\label{origin}
 D_{n+1}(x)=\frac{n(n+1)^2(n+2)}3x^2+O(x^3).
\end{equation}
This coefficient is positive. 
From \eqref{exp+N}, $x^n N_n(1/x)=N_n(x)$ for $x\ne0$, and hence
\begin{equation}\label{recip}
 x^{2n+2}D_{n+1}(1/x)=D_{n+1}(x).
\end{equation}
Together with \eqref{origin}, this proves that the degree is exactly $2n$.

For the remaining root assertions, write $y=\cos\theta$, $0<\theta<\pi$. The identity
$$
 U_n(\cos\theta)=\sum_{j=0}^{n}e^{i(n-2j)\theta}
$$
shows that $|U_n(z)|<n+1$ for $-1<y<1$: equality in the triangle inequality would require $e^{2i\theta}=1$. 
Every zero of $U_n'(z)$ lies in $(-1,1)$ by Rolle's theorem and the degree of $U_n'$. 
Thus $U_n(z)^2-(n+1)^2$ has no multiple zeros, since at any zero $U_n(z)\ne0$ and $U_n'(z)\ne0$. 
Its only real zeros are $\pm1$ by the interior and exterior inequalities. 
The transformation \eqref{mobius} is invertible away from $x=1$, $z=-1$, with derivative $2/(1-x)^2\ne0$. 
Every nonzero root of $D_{n+1}(x)$ therefore corresponds to a simple nonreal root in the open unit disk. 
The nonzero prefactor in \eqref{key} preserves multiplicity at these points. 
This completes the proof.
\end{proof}

\begin{corollary}
Every coefficient of $D_{n+1}(x)/x^2$ is strictly positive. 
Its zeros are invariant under conjugation and reciprocal inversion.
\end{corollary}
\begin{proof}
The leading coefficient is positive by \eqref{origin} and \eqref{recip}. 
Each conjugate root pair $\zeta,\overline\zeta$ contributes the factor $x^2-2\RePart(\zeta)x+|\zeta|^2$, 
whose three coefficients are positive. 
Their product has positive coefficients; the constant case follows from $D_2(x)=4x^2$. 
Real coefficients give conjugation symmetry, while \eqref{recip} gives reciprocal symmetry.
\end{proof}

\section{A general exterior-disk principle}\label{sec:general}
The argument of Lemma~\ref{disk} is not restricted to Chebyshev polynomials.
\begin{theorem}\label{thm:general}
Let $P$ be a real polynomial of degree $d\geq1$, with $P(-z)=(-1)^dP(z)$ and all its zeros in $(-1,1)$. 
For $c\geq0$ put
$$
 H_{P,c}(x)=(1-x)^{2d}\left[P\left(\frac{1+x}{1-x}\right)^2-c^2\right].
$$
Then $H_{P,c}$ is weakly Hurwitz stable if and only if $c\leq |P(1)|$, 
and strictly Hurwitz stable if and only if $c<|P(1)|$. At $c=|P(1)|$ 
it has degree $2d-1$ and a simple zero at the origin. 
If $P$ has a nonzero root, then all its other zeros are strictly in the left half-plane. 
If $c>|P(1)|$, then it has exactly two positive real zeros, distinct and reciprocal.
\end{theorem}
\begin{proof}
Write $P(z)=a z^\epsilon\prod_j(z^2-r_j^2)$, where $0\leq r_j<1$, $\epsilon\in\{0,1\}$. 
For $|z|\geq1$,
\begin{equation}\label{eq:strength}
 |P(z)|\geq |P(1)|\,|z|^d,
\end{equation}
since $|z^2-r_j^2|\geq |z|^2-r_j^2\geq |z|^2(1-r_j^2)$. 
If some $r_j>0$, then equality on the unit circle occurs only at $z=\pm1$. 
Moreover $|P(z)|$ increases strictly from $|P(1)|$ to infinity on $[1,\infty)$, 
by the same factorization. The substitution \eqref{mobius} therefore gives 
the claimed thresholds and the two positive reciprocal zeros in the supercritical case; 
$x=1$ is never a zero since $H_{P,c}(1)=2^{2d}a^2$. 
At the critical level, $P'(1)/P(1)=\epsilon+\sum_j2/(1-r_j^2)>0$, 
so the zero at $x=0$ is simple. 
The reciprocity $x^{2d}H_{P,c}(1/x)=H_{P,c}(x)$ gives the degree assertion.
\end{proof}
In particular this theorem applies to symmetric Jacobi polynomials and to Gegenbauer polynomials with positive parameter. It addresses level sets of a single polynomial; stability of differences of products of different degrees requires further arguments.

\section{Further applications and open problems}\label{sec:applications}

\subsection{Weighted generalized Narayana polynomials}
In the notation of the introduction, define, for $n\ge1$ and $r\ge1$,
\[
 W_n^{(r)}(x)=\binom{n+2r-1}{n-1}N_n^{(r)}(x)
 =x(1-x)^{n-1}C_{n-1}^{(r+1/2)}\!\left(\frac{1+x}{1-x}\right).
\]
Here the binomial coefficient is interpreted by its usual polynomial extension.
The letter $W$ distinguishes this family from the auxiliary polynomial $M_k(t,u)$ in Section~\ref{sec:finite}.

\begin{corollary}\label{cor:weighted-narayana}
For $r\ge1$ and $1\le l<i\le j<k$, $i+j=l+k=s$, the polynomial
\[
 \frac{W_i^{(r)}(x)W_j^{(r)}(x)-W_l^{(r)}(x)W_k^{(r)}(x)}{x^2}
\]
has degree $s-2$ and is strictly Hurwitz stable, with positive coefficients, except when $r=1$ and $(l,i,j,k)=(1,2,2,3)$. In the exceptional case it is a positive multiple of $1+x^2$.
\end{corollary}
\begin{proof}
Put $\lambda=r+1/2$. 
The polynomial is the Cayley transform, with exponent $s-2$, of $\Delta_{i-1,j-1;l-1,k-1}^{(\lambda)}$. 
Corollary~\ref{cor:strong} and the argument in Section~\ref{sec:major} give the zero locations. 
Its constant and leading coefficients both equal the difference of the corresponding products of $C_h^{(\lambda)}(1)$, by parity. 
This difference is positive by strict log-concavity of $(C_k^{(\lambda)}(1))_{k\ge0}$ for $\lambda>1/2$. 
Hence the degree is $s-2$, and in the strict case all coefficients are positive by real factorization. 
In the exceptional case \eqref{eq:minimal} gives $3(1+x^2)$.
\end{proof}
The normalization is essential: this corollary concerns weighted, rather than normalized, generalized Narayana polynomials. By \eqref{eq:cayley}, $W_{n-1}^{(3/2)}(x)=N_n(x)/2$ for $n\ge2$.

\subsection{Products of minuscule polynomials}
\begin{corollary}\label{cor:min-dominance}
Let $\alpha\trianglerighteq\beta$ be distinct partitions of the same integer $d$, padded with zeros to length $m$. Then
$$
 \frac{1}{x^m}\left(\prod_{j=1}^m N_{\beta_j+2}(x)-\prod_{j=1}^m N_{\alpha_j+2}(x)\right)
$$
is strictly Hurwitz stable, has degree $d$, and has positive coefficients.
\end{corollary}
\begin{proof}
By \eqref{eq:cayley} the polynomial is $2^m$ times the Cayley transform, with exponent $d$, 
of the difference in \eqref{eq:major} at $\lambda=2$. 
Corollary~\ref{cor:dominance} gives strict stability. 
Strict log-concavity of $C_k^{(2)}(1)$ and dominance give a positive constant coefficient, 
which by reciprocity equals the coefficient of $x^d$. 
The remaining coefficients are positive by real factorization.
\end{proof}
This extends the minuscule stability result from two factors to arbitrary dominance-indexed products 
(with all minuscule indices at least two).

\subsection{Stable linear combinations}
\begin{proposition}\label{prop:linear-combinations}
Let $\lambda>3/2$ and let $\beta,\alpha^{(1)},\ldots,\alpha^{(m)}$ be partitions of the same integer $d$, 
with $\alpha^{(j)}\trianglerighteq\beta$ and $\alpha^{(j)}\ne\beta$ for every $j$. 
For any complex numbers $a_1,\ldots,a_m$ with $\sum_{j=1}^m|a_j|\le1$, the polynomial
$$
 \prod_i C_{\beta_i}^{(\lambda)}(z)-\sum_{j=1}^m a_j\prod_i C_{\alpha_i^{(j)}}^{(\lambda)}(z)
$$
has degree $d$ and is strictly Schur stable.
\end{proposition}
\begin{proof}
For $|z|\ge1$, the dominance factorization in Section~\ref{sec:major} and Theorem~\ref{thm:main} show that each quotient
$$
 \frac{\prod_i C_{\alpha_i^{(j)}}^{(\lambda)}(z)}{\prod_i C_{\beta_i}^{(\lambda)}(z)}
$$
has modulus strictly less than one. The triangle inequality proves nonvanishing in the closed exterior. 
The same strict inequality holds for the limiting quotients at infinity, 
since each is a nonempty product of factors $q_k<1$ from Section~\ref{sec:major}. 
Thus the leading coefficient cannot vanish.
\end{proof}
The proposition also gives a joint zero-free region in the exterior variable $z$ and the coefficient variables $a_j$. 
Its conclusion holds at $\lambda=3/2$ as well if $\sum_j|a_j|<1$.

\subsection{Open problems}
The first question concerns the shifted-parameter coefficients in
Section~\ref{sec:finite}.
\begin{conjecture}\label{conj:coefficient}
For every $k\ge1$, $i\ge0$ and $0\le u\le1$, one has $[t^i]\mathcal D_k(t,u)\ge0$, with $\mathcal D_k(t,u)$ defined in \eqref{eq:integerD}.
\end{conjecture}
Proposition~\ref{prop:finite} and the explicit formula for $k=1$ establish this in the certified range. The analytic cutoff proves ordinary positivity, not positivity of the individual shifted-parameter coefficients in higher degrees. An algebraic proof of this conjecture would give a different approach to the modulus inequality on the unit circle.

Two further questions concern extensions of the setting.
First, determine the parameter pairs $a,b>-1$ for which the standard Jacobi polynomials satisfy
\[
 |P_{k-1}^{(a,b)}(z)P_{k+1}^{(a,b)}(z)|\le |P_k^{(a,b)}(z)|^2
 \qquad(k\ge1,\ |z|\ge1).
\]
The endpoint evaluations at $1$ and $-1$ imply the necessary conditions $a,b\ge0$. The standard Jacobi normalization differs by a degree-dependent factor from the Gegenbauer normalization, so the present theorem does not directly settle even the symmetric Jacobi case.

Second, determine for which $\lambda>0$ and $m\ge3$ the nonzero Hankel determinants
\[
 \det\bigl[C_{n+i+j}^{(\lambda)}(z)\bigr]_{0\le i,j<m},\qquad n\ge0,
\]
are weakly or strictly Schur stable. The case $m=2$ is the adjacent Tur\'an problem, up to sign. Higher-order determinants require further arguments; pairwise modulus inequalities alone do not establish their stability.

\appendix
\section{Reproducing the exact verifications}\label{app:reproducibility}

The supplementary archive contains the five verification programs and
the partition data used in the proofs of Theorems~\ref{thm:main}
and \ref{thm:reverse}. The following table identifies the role of each file.

\begin{center}
\begin{tabular}{@{}lp{0.56\linewidth}@{}}
\toprule
File & Verification \\
\midrule
\texttt{verify\_revised\_sector.py} &
Two rational inequalities and the eleven interval bounds in Section~\ref{sec:ratio}. \\
\texttt{verify\_aux.py} &
Lower-half coefficient positivity and the quadratic bound in Section~\ref{sec:coeff}. \\
\texttt{verify\_degrees.cpp} &
The finite range \(2\le k\le176\) in Section~\ref{sec:finite}. \\
\texttt{reverse\_exact.cpp} &
The remaining arc for \(k\ge45\) in Section~\ref{sec:reverse-box}. \\
\texttt{reverse\_partition.txt} &
The midpoint-bisection tree replayed by \texttt{reverse\_exact.cpp}. \\
\texttt{reverse\_small\_degree.cpp} &
The finite range \(1\le k\le44\) in Section~\ref{sec:reverse-finite}. \\
\bottomrule
\end{tabular}
\end{center}

The archive's \texttt{README.md} gives the software requirements,
replay commands and expected outputs. The independent proof at
\(\lambda=2\) in Section~\ref{sec:lambda2} and the proof of
Theorem~\ref{main} in Section~\ref{sec:minuscule} use analytic arguments.

\end{document}